\pdfoutput=1
\documentclass[preprint,10pt]{elsarticle}

\usepackage[margin=1.25in]{geometry}
\usepackage{amsfonts,amssymb,amsmath}
\usepackage{amsthm,mathtools}
\usepackage{graphicx}
\usepackage{svg}
\usepackage{enumitem}
\setlist{nosep}

\usepackage{dcolumn}
\usepackage{bm}
\usepackage{color}
\usepackage{epsfig}
\usepackage{multirow}
\usepackage{mathrsfs}
\usepackage{hyperref}
\usepackage{epstopdf}
\usepackage{subcaption}
\usepackage{autobreak}
\usepackage{tikz}
\usetikzlibrary{calc}
\usepackage{placeins}
\usepackage{float}
\usepackage{algorithm}
\usepackage{algpseudocode}
\algnewcommand\algorithmicinput{\textbf{Input:}}
\algnewcommand\Input{\item[\algorithmicinput]}
\algnewcommand\algorithmicoutput{\textbf{Output:}}
\algnewcommand\Output{\item[\algorithmicoutput]}
\usepackage{longtable}

\newcommand{\V}[1]{\boldsymbol{#1}}
\newcommand{\M}[1]{\mathbf{#1}}
\newcommand{\norm}[1]{\left\Vert #1\right\Vert }
\newcommand{\abs}[1]{\left|#1\right|}

\newcommand{\R}{\mathbb{R}}
\newcommand{\bigO}{{\mathcal O}}

\newtheorem{theorem}{Theorem}[section]
\newtheorem{proposition}[theorem]{Proposition}

\theoremstyle{remark}
\newtheorem{remark}[theorem]{Remark}

\newcommand{\CCM}{Center for Computational Mathematics, Flatiron Institute, New York, NY 10010, USA}
\newcommand{\CCQ}{Center for Computational Quantum Physics, Flatiron Institute, New York, NY 10010, USA}

\definecolor{DarkGreen}{RGB}{0,128,32}

\newcommand{\eps}{\varepsilon}
\newcommand{\dd}{\,d}

\newcommand{\inc}{\mathrm{inc}}

\newcommand{\PEC}{\mathrm{PEC}}
\newcommand{\ext}{\mathrm{ext}}

\biboptions{sort&compress}

\begin{document}

\begin{frontmatter}

  \title{A
    boundary integral electrostatics solver for
    polyhedral domains using generalized Chebyshev edge quadratures}

\author[1]{Xuanzhao Gao}
\ead{xgao@flatironinstitute.org}

\author[1,2]{Jason Kaye} \ead{jkaye@flatironinstitute.org}

\author[1]{Alex Barnett}
\ead{abarnett@flatironinstitute.org}

\address[1]{\CCM}
\address[2]{\CCQ}

\begin{abstract}
  We present a
  boundary integral equation (BIE) method for three-dimensional
  Laplace transmission
  problems with
  edges and corners, where the solution gradient
  (and thus density) is generally singular.
  For each edge, this density singularity is described
  by a set of non-integer powers, extracted via a %
  nonlinear eigenvalue problem.
  We then construct generalized Chebyshev quadrature (GCQ) rules that resolve these powers.
  The GCQ rules are incorporated into a high-order Nystr\"om discretization of the BIE using tensor-product quadratures on quadrilateral
  meshes, paired with adaptive near-singular quadrature corrections and a fast multipole accelerated iterative solution.
  By resolving edge singularities with GCQ, refinement is needed only at corner points,
  and can be quite modest.
  No special corner quadratures are needed.
  The resulting solver achieves high accuracy with %
  fewer unknowns and faster computation times than prior work.
  In various conductor capacitance and multi-domain dielectric polarizability tests, it
  achieves 13 to 15 digit accuracies in around 10 to 100 seconds.
  For example, in 20 seconds on a workstation we get 15 digits in the capacitance of the cube,
  which in turn we validate with a 20-digit solution in quad-precision arithmetic.
  When compared to edge-refinement, the method allows $10\times$ fewer unknowns
  in a large-scale Coulomb engineering application.
\end{abstract}
\end{frontmatter}

\section{Introduction}
The need to solve Laplace's equation with given interface transmission or boundary conditions
arises in many fields,
including electrostatics, magnetostatics, electrical and thermal conductivity, porous media,
homogenization (the bulk properties of composite materials), diffusion, %
plasmonics, and probability.
In electrostatics alone, applications with
piecewise-constant dielectrics and/or conductors include
capacitance extraction \cite{HELSING2013445,WangWhite2020,BetckeHaberlPraetorius2019},
microelectromechanical systems \cite{SenturiaAluruWhite1997,PanchalHiptmair2022},
high-voltage insulation \cite{TakumaTechaumnat2010}, and
Coulomb engineering \cite{GaoRosnerKayeBarnett2026}.    %
Numerical solvers that remain accurate and efficient
for complicated geometries are thus crucial.
This problem is also a
paradigm for other constant-coefficient elliptic boundary value problems (BVPs)
such as Helmholtz, Maxwell, Stokes, and elasticity, to which the methods we present
may be adapted.

\begin{figure}[t]
    \centering
    \includegraphics[height=0.288\linewidth]{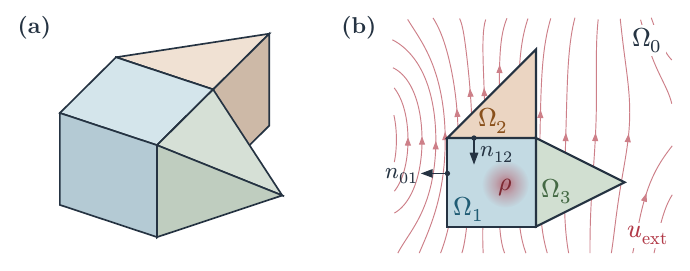}
    \caption{A set of dielectric polyhedra,~$\{\Omega_i\}_{i = 1}^M$, in a vacuum background~$\Omega_0$.
    (a) Three-dimensional view.
    (b) Horizontal cross-section at half height.
      The unit normal $n_{ij}$ on the interface between $\Omega_i$ and $\Omega_j$ points into $\Omega_{\min(i,j)}$,
      the red curves are external field lines $-\nabla u_\ext$, and $\rho$ is a free source charge density.}
    \label{fig:configuration}
\end{figure}

We consider polyhedra---one or more bounded three-dimensional (3D) domains with flat faces, edges, corners, and possibly multi-material junctions---noting that many of the above settings involve such geometries.
We use the language of electrostatics, but the reader should keep in mind
the many other applications of the same BVP.
The polyhedra are denoted by $\{\Omega_i\}_{i = 1}^M$, and have constant positive isotropic dielectric permittivities $\{\eps_i\}_{i = 1}^M$.
The background is denoted by~$\Omega_0=\mathbb R^3\setminus\overline{\Omega_1\cup\dots\cup\Omega_M}$, with permittivity $\eps_0=1$ (vacuum).
The boundary of $\Omega_i$ is denoted by~$\partial\Omega_i$, with $\Gamma=\bigcup_{i=1}^M\partial\Omega_i$.
Each shared interface $\Gamma_{ij} = \partial\Omega_i\cap\partial\Omega_j$ has unit normal vector
$n_{ij}$ defined to point into $\Omega_{\min(i,j)}$; see Fig.~\ref{fig:configuration}.
We drop the subscripts on $n$ when it causes no ambiguity.
Let~$f |_{\partial\Omega_i}$ denote the limit of a function~$f$ on~$\partial\Omega_i$ taken from~$\Omega_i$, and~$\partial_{n_{ij}} = n_{ij} \cdot \nabla$ denote a normal derivative.
The physical (total) potential $\phi$ solves the following transmission problem
\cite[\S4]{CostabelDaugeNicaise1999} \cite{claeys17}
\begin{subequations}\label{eq:governing}
\begin{align}
    -\eps_i\Delta\phi(x) &= \rho(x) && x \in \Omega_i,\ i=0,\dots,M, \label{eq:governing-poisson}\\
    \phi|_{\partial\Omega_i} &= \phi|_{\partial\Omega_j} && \text{on } \Gamma_{ij}, \label{eq:governing-continuity}\\
    \eps_i\,\partial_{n}\phi|_{\partial\Omega_i} &= \eps_j\,\partial_{n}\phi|_{\partial\Omega_j} && \text{on } \Gamma_{ij}, \label{eq:governing-flux}\\
    \lim_{|x|\to\infty} (\phi(x) - u_\ext(x)) &= 0. && \label{eq:governing-far}
\end{align}
\end{subequations}
Here $u_\ext$ is an external potential which is harmonic in~$\mathbb{R}^3$,
while $\rho$ is a free source charge density.
Conductors are considered as a special case of dielectrics with $\eps_i\to\infty$, with an extra constraint of total charge or potential on each conductor~\cite{HELSING2013445}.

Various numerical methods have been developed to solve the above BVP, including volumetric discretizations, mesh-free methods, and boundary integral methods.
Volumetric methods, such as finite difference~\cite{GilsonSharpHonig1988,HolstSaied1993,BakerEtAl2001} and finite element methods~\cite{Jin2014,ChenZou1998,HolstBakerWang2000, BabuskaRheinboldt1978}, directly discretize the materials and the surrounding environment.
Some such methods build special discretizations incorporating the jump conditions
\cite{LeVequeLi1994,BurmanEtAl2015} %
to avoid the cost of generating interface-fitted meshes.
Volumetric methods are flexible and can handle continuous coefficient variations, but the number of unknowns grows with the volume, and approximate decay conditions are needed~\cite{BaylissGunzburgerTurkel1982}.
Mesh-free methods include random walk methods \cite{MASCAGNI2004465}, which suffer from
slow convergence,
and the method of fundamental solutions~\cite{FairweatherKarageorghis1998},
which requires solving large ill-conditioned linear systems.

Boundary integral equation (BIE) methods~\cite{Atkinson1997,Kress2014,SauterSchwab2011} express the solution in terms of layer potentials on~$\Gamma$, so that only the material interfaces need to be discretized,
while the decay condition at infinity is satisfied automatically.
To reformulate Eq.~\eqref{eq:governing} as a BIE, we first decompose the potential as
\begin{equation}\label{eq:potential-decomposition}
    \phi = u_{\inc} + u,
\end{equation}
where~$u_\inc$ is the ``incident'' potential
\begin{equation}\label{eq:incident-potential}
  u_\inc(x):=u_\ext(x)+\sum_{i=0}^M\frac{1}{\eps_i}\int_{\Omega_i}\frac{\rho(y)}{4\pi|x-y|}\dd y,
  \qquad x\in\R^3,
\end{equation}
while~$u$ is the ``scattered'' potential (borrowing the language of scattering theory).
Substituting Eqs.~\eqref{eq:potential-decomposition} and~\eqref{eq:incident-potential} into Eq.~\eqref{eq:governing} shows that~$u$ satisfies the BVP
\begin{subequations}\label{eq:scattered-potential-governing}
\begin{align}
    -\eps_i\Delta u(x) &= 0 && x \in \Omega_i,\ i=0,\dots,M,\\
    u|_{\partial\Omega_i} - u|_{\partial\Omega_j} &= 0 && \text{on } \Gamma_{ij},\\
    \eps_i\,\partial_{n}u|_{\partial\Omega_i}-\eps_j\,\partial_{n}u|_{\partial\Omega_j} &= -(\eps_i-\eps_j)\,\partial_{n}u_\inc && \text{on } \Gamma_{ij}, \label{eq:scattered-flux}\\
    \lim_{|x|\to\infty} u(x) &= 0. &&
\end{align}
\end{subequations}
Choosing the indirect BIE method, we represent~$u$ as a Laplace single-layer potential~\cite[Ch.~6]{Kress2014} on~$\Gamma$,
\begin{equation}\label{eq:slp-representation}
    u(x) = \int_\Gamma\frac{\sigma(y)}{4\pi|x-y|}\dd S_y, \qquad x\in \R^3,
\end{equation}
$\sigma$ being the unknown density function, and $\dd S$ the surface element.
The jump relations of the single-layer potential and the flux data~\eqref{eq:scattered-flux} together imply that $\sigma$ solves the BIE
\begin{equation}\label{eq:bie}
  \lambda(x)\,\sigma(x)+(D^{\mathsf T}\sigma)(x) \; = \;
  -\partial_{n}u_\inc(x),\qquad x\in\Gamma.
\end{equation}
Here~$\lambda$ is an {\em inverse contrast} function defined on $\Gamma$ as
\begin{equation}\label{eq:lambda}
  \lambda(x):=\frac{\eps_{\max(i,j)}+\eps_{\min(i,j)}}{2(\eps_{\max(i,j)}-\eps_{\min(i,j)})}, \qquad x\in\Gamma_{ij},
\end{equation}
where the max/min indexing simply matches the $n_{ij}$ orientation.
$D^{\mathsf T}$ is the adjoint double-layer boundary integral operator, defined by the improper integral
\begin{equation}\label{eq:DT}
  (D^{\mathsf T}\sigma)(x): =\int_\Gamma K(x,y)\,\sigma(y)\dd S_y, 
  \qquad
  K(x,y) := \frac{(y-x)\cdot n(x)}{4\pi|x-y|^3},
  \qquad
  x,y \in \Gamma.
\end{equation}
Note that the kernel could be denoted by $K(n(x),x,y)$, for which the above is an abbreviation.
Eq.~\eqref{eq:bie} is a Fredholm integral equation of the second kind,
and thus remains well conditioned under discretization.
See \cite[Ch.~3]{SauterSchwab2011} for theory in the Sobolev setting $\sigma\in H^{-1/2}(\Gamma)$, which
covers the integrable singularities in the present work.
The BIE can be discretized by high-order locally-corrected Nystr\"om quadratures
\cite{CaninoEtAl1998,BrunoKunyansky2001,YingBirosZorin2004,BremerGimbutas2013,KlocknerEtAl2013,GreengardONeilRachhVico2021}
This yields a dense square linear system whose solution can be accelerated to linear or near-linear scaling by
fast algorithms such as the fast multipole method~\cite{GreengardRokhlin1987,GreengardRokhlin1997,MalhotraBiros2015}, the dual-space multilevel kernel-splitting (DMK) framework~\cite{JiangGreengard2025,afKlintebergEtAl2025,GaoGreengardJiang2026}, the precorrected FFT method~\cite{PhillipsWhite1997}, hierarchical matrices~\cite{Hackbusch1999,Bebendorf2000}, or other fast direct solvers~\cite{GreengardEtAl2009,HoGreengard2012,HoYing2016}.

For the above reasons, boundary integral methods with Nystr\"om discretization are well suited to piecewise-constant dielectrics in an unbounded background.
However, standard quadrature rules lose high-order accuracy near edges and corners, where the electric field and the layer density are generally singular \cite{Meixner1972,Kondratev1967,Dauge1988,Grisvard1992,CostabelDauge1993}.
In three dimensions, edges and vertices are usually resolved by graded or adaptively refined meshes~\cite{vonPetersdorffStephan1990,HolmMaischakStephan2008,BetckeHaberlPraetorius2019,GaoRosnerKayeBarnett2026} or by changes of variables that cluster the discretization toward the edges~\cite{BrunoGarza2020}.
However, resolving edge singularities by refinement toward edges is expensive in 3D because either
one retains a panel aspect ratio $\bigO(1)$,
which forces wasteful over-refinement {\em along} each edge,
or one embraces arbitrarily high aspect ratios, with high costs due to a growing number of panels
falling into the near field \cite[\S6.2]{GreengardONeilRachhVico2021}.
Another approach is the recursive compressed inverse preconditioning (RCIP) method, originally developed for corner singularities in 2D \cite{HelsingOjala2008}.
RCIP uses repeated Schur complements to eliminate the unknowns on a dyadically refined mesh, leaving a
coarse-level scattering matrix.
In a groundbreaking paper, Helsing and Perfekt~\cite{HELSING2013445} extended this to 
the edge and corner singularities of a cube, achieving 13-digit accuracy (the highest reported to date)
for its capacitance.
However, RCIP has not been extended to general 3D geometries.

The solution and density singularities near edges have been analyzed in many cases, including dielectric wedges~\cite{AndersenSolodukhov1978}, metal-dielectric
wedges~\cite{VanBladel1985}, junctions of four right-angled wedges~\cite{BressanGamba1994}, and electrode-insulator junctions in high-voltage equipment~\cite{TakumaKounoMatsuda1978,Takuma1991}.
For BIE, the corresponding expansions of the layer density at edges and corners have been derived for the Laplace equation~\cite{ZARGARYAN1984120,CostabelStephan1985,SerkhRokhlin2016,Serkh2019,HuaLaiXieZhang2026}, for transmission problems on polygons~\cite{Hoskins2018}, and at triple junctions~\cite{HoskinsRachh2020}.
Those studies have shown that the layer density has a local expansion in non-integer powers of the distance to the edge, with the leading power typically negative~\cite{AndersenSolodukhov1978,VanBladel1985,BressanGamba1994,Hoskins2018,HoskinsRachh2020}.
In 3D, Galerkin methods have incorporated singular basis functions for edge behavior~\cite{GragliaLombardi2008},
but only for perfectly conducting wedges, and are limited to only a few digits of accuracy.
To our knowledge, the full set of edge power-law singularities of general 3D multi-material junctions has not previously been incorporated into a BIE discretization.

In this work, we first characterize the singularity of the layer density near edges by its set of non-integer powers:
the roots of a nonlinear eigenvalue problem resulting from polar separation of variables.
From these powers, we construct 1D generalized Chebyshev quadrature (GCQ) rules resolving the edge density,
proposing a novel weighted variant that is stable even as the leading power approaches $-1$.
We then incorporate the GCQ rules into a Nystr\"om discretization of the boundary integral equation.
We show that combining GCQ for edges with
mesh refinement toward the vertices is sufficient to solve electrostatic problems on polyhedra with high accuracy. %
In particular, we do not find it necessary to
construct special quadratures for corners, nor to know their singularities,
because adaptive refinement towards a single point is cheap.
We apply the resulting solver to three classes of problems: the capacitance of conductors, the polarization of composite dielectrics, and screened electron repulsion integrals for quantum many-body calculations (Coulomb engineering) in a heterogeneous dielectric environment.

\begin{remark}
  Our work is closest in spirit to that of Helsing and Perfekt~\cite{HELSING2013445}, in that we use
  edge panels with a product of a special quadrature transverse to the edge and a standard quadrature
  along it, thus need refine only at corners.
  Yet, there are major differences:
  a) We use power-law families and GCQ instead of 2D RCIP.
  b) We observe that corner-touching panels using GCQ edge quadratures in both directions
  give remarkably high accuracy (plots in Section~\ref{sec:numerical-results} show far-field errors of $10^{-7}$ {\em without} refinement), so that only mild corner refinement is needed and 3D corner RCIP is avoided.
  c) We use a faster-converging energy method to extract the capacitance.
\end{remark}

This paper is organized as follows.
Section~\ref{sec:dielectric-edge-singularity} reviews edge singularities at dielectric and perfectly conducting (PEC) junctions and characterizes the local power-law behavior of the single-layer density.
Section~\ref{sec:gcq} describes the construction of GCQ rules and the associated density interpolants.
Section~\ref{sec:nystrom} incorporates these rules into a Nystr\"om discretization, including panel quadrature and near-field evaluation.
Section~\ref{sec:numerical-results} presents the capacitance extraction, and numerical tests for conducting polyhedra, composite dielectric polyhedra, and screened electron repulsion integrals.
We draw some conclusions in Section~\ref{sec:conclusion}.
Three appendices gather details that would impede the flow of the main text.

\section{Multi-material dielectric edge singularities} \label{sec:dielectric-edge-singularity}

\begin{figure}[t]
    \centering
    \includegraphics[width=0.8\linewidth]{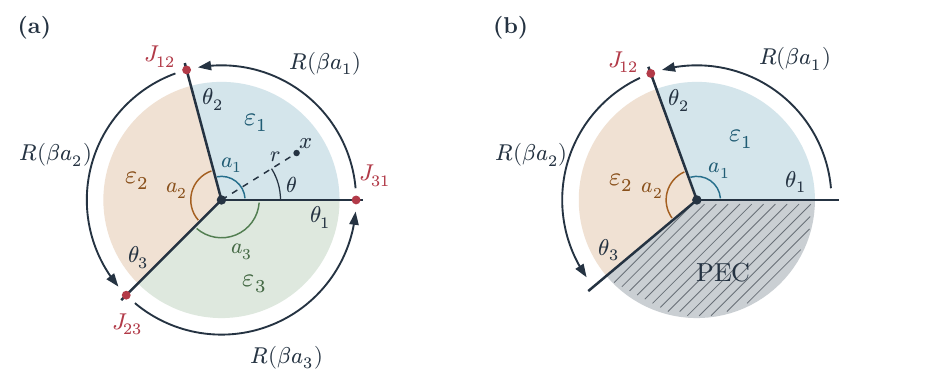}
    \caption{The junction problem reduced to the plane normal to an edge.
    (a) Three dielectric sectors of openings $a_j$ and permittivities $\eps_j$.
    (b) Two dielectric sectors and a perfectly conducting (PEC) sector.
    }
    \label{fig:junction}
\end{figure}

In this section, we review
Laplace multi-material transmission problem singularities in the neighborhood of a straight edge.
Our goal is to give an accessible derivation of the relevant set of powers of distance from the edge,
including the PEC case, in a form useful for numerical implementation.
The rigorous analysis is technical and for that the reader is directed to, e.g.,
\cite{Kondratev1967,Dauge1988,Grisvard1992,CostabelDauge1993,NicaiseSandig1994a,CostabelDaugeNicaise1999}.
Then from the solution gradient (field)
we extract the singularities of the single-layer density $\sigma$ in
\eqref{eq:slp-representation}.

By assuming smooth behavior along the edge, the problem reduces to a 2D multi-sector Laplace
transmission problem
(for a rigorous justification see \cite[\S4.2]{CostabelDaugeNicaise1999} and references within).
Thus we first study a junction of~$N_m$ dielectric sectors with finite permittivities~$\{\eps_j\}_{j=1}^{N_m}$, interfaces at~$\{\theta_j\}_{j=1}^{N_m}$, and openings~$a_j=\theta_{j+1}-\theta_j$ summing to~$2\pi$, as shown in Fig.~\ref{fig:junction}(a).
By convention, we take~$\eps_{N_m + 1} = \eps_1$ and~$\theta_{N_m+1} = \theta_1 + 2\pi$.
In 2D polar coordinates,
the physical potential $\phi$ satisfies the Laplace equation in each sector
\begin{equation}
    \frac{\partial^2 \phi}{\partial r^2} + \frac{1}{r}\frac{\partial \phi}{\partial r} + \frac{1}{r^2}\frac{\partial^2 \phi}{\partial \theta^2} = 0, \qquad \theta_j<\theta<\theta_{j+1}.
\end{equation}
A separation of variables ansatz $\phi(r,\theta)=r^{\beta}\Phi(\theta)$ gives an angular ODE in each sector:
\begin{equation}\label{eq:angular-ode}
    \Phi''(\theta) + \beta^2\Phi(\theta) = 0, \quad \theta_j<\theta<\theta_{j+1}.
\end{equation}
On each interface between sectors, the potential and the normal flux are continuous, giving
\begin{equation}\label{eq:angular-transmission}
    \Phi^-(\theta_{j+1}) - \Phi^+(\theta_{j+1}) = 0, \qquad
    \eps_j\,{\Phi'}^-(\theta_{j+1}) - \eps_{j+1}\,{\Phi'}^+(\theta_{j+1}) = 0, \quad j=1,\dots,N_m,
\end{equation}
where~$\Phi^-$ and~$\Phi^+$ denote the limit of~$\Phi$ from the clockwise and counterclockwise sides of the interface, respectively.
A nonzero, $2\pi$-periodic solution~$\Phi$ only exists for certain powers~$\beta$.
To find them, we solve Eq.~\eqref{eq:angular-ode} in each sector and connect the solutions in adjacent sectors through Eq.~\eqref{eq:angular-transmission}.
In sector~$j$, the general solution of Eq.~\eqref{eq:angular-ode} is
\begin{equation}
    \Phi(\theta) = A_j\cos(\beta(\theta-\theta_j)) + B_j\sin(\beta(\theta-\theta_j)), \quad \theta_j<\theta<\theta_{j+1},
\end{equation}
so that in each sector, the state $(\Phi,\beta^{-1}\Phi')^{\mathsf T}$ is propagated by the ``rotation'' matrix~$R(\beta t)$:
\begin{equation}\label{eq:rotation}
    \begin{pmatrix}
        \Phi(\theta + t)\\
        \beta^{-1}\Phi'(\theta + t)
    \end{pmatrix}
    =
    R(\beta t)
    \begin{pmatrix}
        \Phi(\theta)\\
        \beta^{-1}\Phi'(\theta)
    \end{pmatrix},\quad
    R(\beta t) =
    \begin{pmatrix}
        \cos\beta t & \sin\beta t\\
        -\sin\beta t & \cos\beta t
    \end{pmatrix}.
\end{equation}
Across the interface $\theta=\theta_{j+1}$, the transmission conditions~\eqref{eq:angular-transmission} give
\begin{equation}\label{eq:interface-jump}
    \begin{pmatrix}
        \Phi^+(\theta_{j+1})\\
        \beta^{-1}{\Phi'}^+(\theta_{j+1})
    \end{pmatrix}
    =
    J_{j,j+1}
    \begin{pmatrix}
        \Phi^-(\theta_{j+1})\\
        \beta^{-1}{\Phi'}^-(\theta_{j+1})
    \end{pmatrix},\quad
    J_{j,j+1} =
    \begin{pmatrix}
        1 & 0\\
        0 & \eps_j/\eps_{j+1}
    \end{pmatrix}.
\end{equation}
Alternating matrix multiplications gives the $2\times 2$ round-trip transmission matrix
\begin{equation}\label{eq:transition-matrix}
    T(\beta) = J_{N_m,N_m+1}R(\beta a_{N_m})\cdots J_{2,3}R(\beta a_2)\,J_{1,2}R(\beta a_1),
\end{equation}
which propagates the state over one period in~$\theta$:
\begin{equation}
    \begin{pmatrix}
        \Phi^+(\theta_{N_m+1})\\
        \beta^{-1}{\Phi'}^+(\theta_{N_m+1})
    \end{pmatrix}
    =
    T(\beta)
    \begin{pmatrix}
        \Phi^+(\theta_1)\\
        \beta^{-1}{\Phi'}^+(\theta_1)
    \end{pmatrix}.
\end{equation}
A nonzero solution~$\Phi$ exists if and only if the state is unchanged after one period, i.e., there exists a nonzero vector~$v \in \mathbb{R}^2$ such that $T(\beta)v=v$, or equivalently, 
\begin{equation}\label{eq:nonlinear-eigenvalue-dielectric}
    \det\bigl(T(\beta)-I\bigr) = 0.
\end{equation}
The following proposition shows that the roots are real, so that the positive roots of Eq.~\eqref{eq:nonlinear-eigenvalue-dielectric},~$0<\beta_0 \le \beta_1 \le \beta_2 \le \cdots$ are the desired exponents in the potential. (Note that repeated roots do not introduce $\log r$ terms, because of orthogonality of the angular functions.)

\begin{proposition}\label{prop:real-roots} %
    If~$\eps_j>0$ for~$j=1,\dots,N_m$, then every root~$\beta\in\mathbb{C}$ of Eq.~\eqref{eq:nonlinear-eigenvalue-dielectric} is real.
\end{proposition}

\begin{proof}
  The proof is a self-adjointness argument.
    Let~$\beta\neq0$ be a root and $\Phi$ be the corresponding nontrivial, possibly complex-valued, $2\pi$-periodic solution of \eqref{eq:angular-ode}--\eqref{eq:angular-transmission}.
    Multiplying Eq.~\eqref{eq:angular-ode} in sector~$j$ by~$\eps_j\overline{\Phi}$, integrating by parts over~$(\theta_j,\theta_{j+1})$, and summing over~$j$ gives
    \begin{equation}
    \begin{aligned}
        &\sum_{j=1}^{N_m}\eps_j\int_{\theta_j}^{\theta_{j+1}}|\Phi'|^2\,d\theta
        - \sum_{j=1}^{N_m}\eps_j\Bigl(\Phi'(\theta_{j+1}^-)\,\overline{\Phi}(\theta_{j+1}^-) - \Phi'(\theta_j^+)\,\overline{\Phi}(\theta_j^+)\Bigr)\\
        &\qquad = \beta^2\sum_{j=1}^{N_m}\eps_j\int_{\theta_j}^{\theta_{j+1}}|\Phi|^2\,d\theta.
    \end{aligned}
    \end{equation}
    Shifting the index of the terms at~$\theta_j^+$ by one,
    and using the periodicity and continuity of~$\Phi$, the second sum becomes
    \begin{equation}
        \sum_{j=1}^{N_m}\Bigl(\eps_j\,\Phi'(\theta_{j+1}^-) - \eps_{j+1}\,\Phi'(\theta_{j+1}^+)\Bigr)\,\overline{\Phi}(\theta_{j+1}) = 0,
    \end{equation}
    which vanishes term by term by the flux condition in Eq.~\eqref{eq:angular-transmission}.
    We then have
    \begin{equation}
        \sum_{j=1}^{N_m}\eps_j\int_{\theta_j}^{\theta_{j+1}}|\Phi'|^2\,d\theta
        = \beta^2\sum_{j=1}^{N_m}\eps_j\int_{\theta_j}^{\theta_{j+1}}|\Phi|^2\,d\theta.
    \end{equation}
    Since~$\eps_j>0$ and~$\Phi\neq0$, the sum on the right is positive and the sum on the left is nonnegative, so~$\beta^2\ge0$, and~$\beta$ is real.
\end{proof}

We next consider a variant where the last dielectric sector is now a PEC,
as shown in Fig.~\ref{fig:junction}(b).
On the PEC sector,~$\Phi = 0$ on both of its sides, which gives the Dirichlet boundary conditions
\begin{equation}\label{eq:pec-dirichlet}
    \Phi^+(\theta_1) = 0, \quad \Phi^-(\theta_{N_m}) = 0.
\end{equation}
Eq.~\eqref{eq:angular-ode} and~\eqref{eq:angular-transmission} still hold in the dielectric sectors.
We then define the transmission matrix of the dielectric sectors,
\begin{equation}\label{eq:transition-matrix-pec}
    T_\PEC(\beta) = R(\beta a_{N_m-1})\,J_{N_m-2,N_m-1}\cdots J_{1,2}\,R(\beta a_1),
\end{equation}
which propagates the normalized state from one side of the PEC sector to the other side, i.e.,~$\theta_1$ to~$\theta_{N_m}$,
\begin{equation}
    \begin{pmatrix}
        \Phi^-(\theta_{N_m})\\
        \beta^{-1}{\Phi'}^-(\theta_{N_m})
    \end{pmatrix}
    =
    T_\PEC(\beta)
    \begin{pmatrix}
        0\\
        1
    \end{pmatrix}.
\end{equation}
The second condition in~\eqref{eq:pec-dirichlet} then requires~$\Phi^-(\theta_{N_m}) = 0$, so
\begin{equation}\label{eq:nonlinear-eigenvalue-pec}
    \bigl(T_\PEC(\beta)\bigr)_{12} = 0.
\end{equation}
Again all roots $\beta_k$ are real, by the argument of
Proposition~\ref{prop:real-roots}, since the boundary terms on the sides of the PEC sector vanish.

\begin{remark}
  \label{r:multiPEC}
    For junctions including multiple PEC sectors, the dielectric sectors between each consecutive pair of PEC sectors form a group, and each group has its own transmission matrix~$T_\PEC(\beta)$, as in Eq.~\eqref{eq:transition-matrix-pec}.
    Each transmission matrix gives its own characteristic equation~\eqref{eq:nonlinear-eigenvalue-pec}.
    Each root of Eq.~\eqref{eq:nonlinear-eigenvalue-pec} for one group is also a root for the whole junction, since the solution can be extended by~$\Phi\equiv0$ to all other groups.
    The exponents of the junction are therefore the union of the positive roots of Eq.~\eqref{eq:nonlinear-eigenvalue-pec} over all groups.
\end{remark}

Forming a general combination of separable solutions, the 2D solution in the neighborhood of the origin is
\begin{equation}\label{eq:potential-expansion}
    \phi(r,\theta) \sim \sum_{k=0}^{\infty} c_k r^{\beta_k}\,\Phi_k(\theta), \qquad r\to 0
\end{equation}
where~$\beta_k$ are the positive roots of \eqref{eq:nonlinear-eigenvalue-dielectric} or~\eqref{eq:nonlinear-eigenvalue-pec}, and~$\Phi_k$ are the corresponding angular ODE eigenfunctions.
In the 3D case, $r$ is the distance to the edge, while the coefficients $c_k$ are smooth functions along the edge.
From this, one can now extract the form of the surface density $\sigma$ in Eq.~\eqref{eq:slp-representation}.
Considering a dielectric interface between sectors with permittivities~$\eps_1$ and~$\eps_2$,
using \eqref{eq:potential-decomposition}, the smoothness of $u_\inc$, and the jump relation of the single-layer potential,
\begin{equation}\label{eq:density-expansion}
    \sigma = \partial_n\phi^- - \partial_n\phi^+ = \Bigl(1-\frac{\eps_1}{\eps_{2}}\Bigr) \frac{1}{r} \partial_\theta\phi^- \sim \sum_{k=0}^{\infty} c_k \, r^{\beta_k-1}, \qquad r\to 0,
\end{equation}
in a neighborhood of the edge, where again $c_k$ may vary along the edge.
The same set of powers holds for all interfaces (including any PEC ones) meeting at this edge, although the
coefficients may vary.
We thus define the density powers~$\alpha_k$ in non-decreasing order by
\begin{equation}\label{eq:density-powers}
    \alpha_k := \beta_k - 1 > -1, \qquad k=0,1,2,\dots.
\end{equation}
In summary, the density consists of real integrable powers, and may diverge toward the edge.

\begin{figure}[t]
    \centering
    \includegraphics[width=\linewidth]{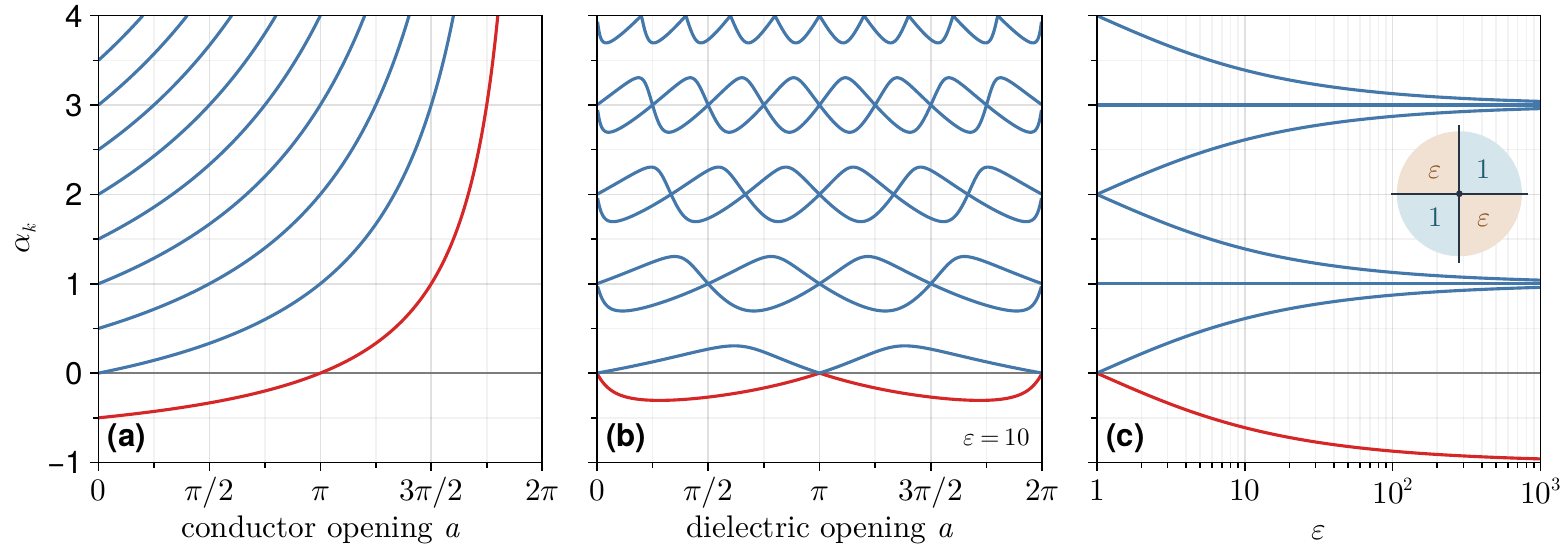}
    \caption{Density powers $\alpha_k$ of wedges in vacuum; the leading power $\alpha_0$ is colored red.
    (a) A perfectly conducting wedge with opening angle $a$. %
    (b) A dielectric wedge of permittivity $\eps=10$ in vacuum with angle $a$.
    (c) A four-material right-angle junction (shown in the inset) with permittivities~$(1, \eps, 1, \eps)$.}
    \label{fig:junction-powers}
\end{figure}

To find the set of powers numerically, we solve the nonlinear eigenvalue problem \eqref{eq:nonlinear-eigenvalue-dielectric} or~\eqref{eq:nonlinear-eigenvalue-pec} for $\beta_k$ on an interval~$(0, Q+1]$
by the bisection method, the ``cut-off'' $Q$ being the largest $\alpha_k$ of interest.
Results for three example junctions are shown in Fig.~\ref{fig:junction-powers}. We plot the first few density powers~$\alpha_k$ of a PEC wedge, a dielectric wedge with~$\epsilon = 10$, and a four-material junction.
For the PEC wedge in Fig.~\ref{fig:junction-powers}(a), we plot the computed powers as functions of the opening~$a$, and observe agreement with the known exponents~$\alpha_k=(k+1)\pi/(2\pi-a)-1$ of a conducting wedge~\cite{Meixner1972}.
For the dielectric wedge in Fig.~\ref{fig:junction-powers}(b), the powers are symmetric about~$a=\pi$, and the leading power satisfies~$\alpha_0<0$ for all~$a$ except~$a=0$, $\pi$, and~$2\pi$, where~$\alpha_0=0$ and the density is smooth.
For the four-material junction in Fig.~\ref{fig:junction-powers}(c), $\alpha_0$ tends to~$-1$,
the limit of integrability, as~$\eps\to\infty$ (as in \cite[\S8]{CostabelDaugeNicaise1999}).

\section{One-dimensional generalized Chebyshev quadratures}\label{sec:gcq}

We next construct quadrature rules and density interpolants for the singular edge density in Eq.~\eqref{eq:density-expansion}.
After identifying the family of functions to be integrated near an edge, we propose a weighted variant of generalized Chebyshev quadrature which integrates these accurately.
This scheme also produces an orthogonal basis defining an interpolant for the singular density, which is needed for adaptive panel refinement and near-field evaluation in Section~\ref{sec:nystrom}.

\subsection{The family of power-laws needed at an edge}\label{sec:edge-function-family}

Consider a quadrilateral panel touching an edge as a surface patch parametrized by~$(s,t)\in[0,1]^2$, where~$s$ controls distance to the edge and~$t$ is the coordinate along it.
The Nystr\"om discretization of Eq.~\eqref{eq:bie} integrates~$\sigma$ against the kernel of~$D^{\mathsf T}$ over the panel.
For target point $y$, the integral over the source panel is
\begin{equation}\label{eq:panel-integral}
    \int_0^1 \int_0^1 \sigma(s,t)\,G(s, t) \dd s \dd t,
\end{equation}
where the adjoint double-layer kernel $G(s, t) = K(x(s,t),y)$ is smooth in~$s$ and $t$ for a target
away from the panel.
From Eq.~\eqref{eq:density-expansion}, $\sigma(s,t) \approx \sum_k c_k(t) \, s^{\alpha_k}$, and for fixed~$y$, expanding~$G$ in a Taylor series gives~$G(s,t)\approx\sum_nb_n(t)\,s^n$, so that Eq.~\eqref{eq:panel-integral} becomes
\begin{equation}\label{eq:edge-integral}
    \sum_{k,n\ge0} \int_0^1 c_k(t)\,b_n(t)\dd t \int_0^1 s^{\alpha_k+n}\dd s \approx \sum_{k,n\ge0} C_{k,n}\int_0^1 s^{\alpha_k+n}\dd s.
\end{equation}
Here~$C_{k,n}$ are integrals of the smooth functions~$c_k(t)\,b_n(t)$ along the edge, which can be evaluated by standard quadrature rules.
Truncating the series in Eq.~\eqref{eq:edge-integral} at a cutoff~$Q$, which sets the overall convergence order, and including the integer powers~$s^n$ for~$n\ge0$, we define the function family
\begin{equation}\label{eq:edge-family}
    \mathcal F=\bigl\{s^{q}:\ q\in\{\alpha_k+n\}_{k,n\ge0} \cup \{n\}_{n\ge0},\ \alpha_0\le q\le Q\bigr\}
    =\{s^{q_j}\}_{j=1}^m,
\end{equation}
where~$m$ is the number of functions in $\mathcal F$, and the distinct exponents~$q_j$ are ordered as~$\alpha_0 = q_1 < q_2 < \dots < q_m \le Q$.

\subsection{Quadrature construction}\label{sec:gcq-construction}

Given the family~$\mathcal F=\{s^{q_j}\}_{j=1}^m$ and a prescribed tolerance~$\tau>0$, we seek a small set of nodes~$0<x_1<\dots<x_r<1$ and weights~$w_1,\dots,w_r$ that integrate every function in~$\mathcal F$ to accuracy~$\tau$:
\begin{equation}\label{eq:quadrature-goal}
    \sum_{i=1}^r w_i\,f(x_i)\approx\int_0^1 f(s)\dd s,\qquad f\in\mathcal F.
\end{equation}
For this we use generalized Chebyshev quadratures (GCQ), a variant of \cite[App.~B]{MalhotraBarnett2024}.
\begin{remark}[GCQ vs GGQ]  %
  \label{r:GCQvsGGQ}
While generalized {\em Gaussian} quadratures (GGQ)
\cite{MaRokhlinWandzura1996,BremerGimbutasRokhlin2010} may
reduce $r$ to about half that of GCQ, they currently require expensive, hand-tuned nonlinear optimization.
Thus, for now, we prefer the rapid and automatic nature of the simpler GCQ scheme.
\end{remark}
Standard GCQ compresses the integrand family with respect to the inner product of~$L^2(0,1)$, which requires the integrands to be square-integrable.
In our setting, however, some edges have leading singular power~$\alpha_0 \le -1/2$
(see Fig.~\ref{fig:junction-powers}(c)), so the functions in~$\mathcal F$ are not square-integrable.
To handle this, we will factor out this power, defining shifted power functions
\begin{equation}\label{eq:factored-functions}
    g_j(s) = s^{q_j - \alpha_0}, \qquad j=1,\dots,m,
\end{equation}
which satisfy~$|g_j(s)|\le 1$ on~$[0,1]$.
We will compress~$\{g_j\}_{j=1}^m$ in a weighted space
$L^2_{\alpha_0}(0,1)$ (see \eqref{eq:weighted-inner-product} below),
whose weight~$s^{\alpha_0}$ is integrable by Eq.~\eqref{eq:density-powers}.
The weighted GCQ construction consists of three steps: discretization, compression, and selection of nodes and weights.

\paragraph{Discretization}
We first discretize~$\mathcal F$ on $(0,1)$ using a composite quadrature with many nodes~\cite{BremerGimbutasRokhlin2010,MalhotraBarnett2024}.
The interval is split into~$(0,\delta]$ and~$[\delta,1]$, where~$\delta\ll1$ is chosen below.
  The functions in~$\mathcal F$ are smooth on~$[\delta,1]$, so, picking a tolerance $\tau$,
  we adaptively subdivide this interval into panels
until
\begin{equation}\label{eq:panel-resolution}
    \abs{f(s)-\sum_{l=1}^{p_L}f(y_l)\,L_l(s)}\le\tau s^{\alpha_0},\qquad s\in[s_a,s_b],
\end{equation}
for all~$f \in \mathcal{F}$ on every panel~$[s_a,s_b]$, where~$y_l$ are the $p_L$ Gauss--Legendre nodes on the panel and~$L_l$ is the Lagrange basis polynomial of degree~$p_L-1$ for~$y_l$.
This criterion controls the interpolation error relative to the leading singular term~$s^{\alpha_0}$.
On~$(0,\delta]$, where the leading term~$s^{\alpha_0}$ is singular, we apply the $p_J$-point Gauss--Jacobi rule for the weight~$s^{\alpha_0}$.
We obtain a preliminary quadrature rule by collecting the nodes~$y_l$ from all panels, with weights~$\nu_l$ given by the Gauss--Legendre weights on~$[\delta,1]$, the Gauss--Jacobi weights (divided by~$y_l^{\alpha_0}$) on~$(0,\delta]$. The result is an $L$-node composite rule:
\begin{equation}\label{eq:panel-rule}
  \int_0^1 f(s)\dd s
  \;\approx\;
  \sum_{l=1}^L\nu_l\,f(y_l),\qquad f\in\mathcal F.
\end{equation}
Its error satisfies
\begin{equation}\label{eq:panel-rule-accuracy}
    \abs{\int_0^1 f(s)\dd s - \sum_{l=1}^L\nu_l\,f(y_l)}
    \le\tau\int_\delta^1s^{\alpha_0}\dd s+\delta^{q_c - \alpha_0}\int_0^\delta s^{\alpha_0}\dd s
     = \bigO(\tau+\delta^{1+q_c}).
\end{equation}
The first term bounds the piecewise Gauss--Legendre error on~$[\delta,1]$, and the second bounds the Gauss--Jacobi error on~$(0,\delta]$, where~$q_c$ is the smallest exponent in~$\mathcal F$ for which~$q_c-\alpha_0$ is not an integer.
We therefore choose~$\delta$ so that~$\delta^{1+q_c}\sim\tau$, ensuring that the contributions of the remaining non-integer powers are comparable to the prescribed tolerance~$\tau$ on $[0,\delta]$.
The resulting panel quadrature is accurate to~$\mathcal O(\tau)$, but typically yields thousands of nodes, far too many for practical use.

\paragraph{Compression}
Using the $L$ nodes~$y_l$ and weights~$\nu_l$ of the above composite quadrature,
we form (recalling \eqref{eq:factored-functions})
the tall $L\times m$ matrix~$A$ given by
\begin{equation}\label{eq:sample-matrix}
    A=\begin{pmatrix}
        g_1(y_1)\sqrt{\nu_1y_1^{\alpha_0}} & g_2(y_1)\sqrt{\nu_1y_1^{\alpha_0}} & \cdots & g_m(y_1)\sqrt{\nu_1y_1^{\alpha_0}}\\
        g_1(y_2)\sqrt{\nu_2y_2^{\alpha_0}} & g_2(y_2)\sqrt{\nu_2y_2^{\alpha_0}} & \cdots & g_m(y_2)\sqrt{\nu_2y_2^{\alpha_0}}\\
        \vdots & \vdots & & \vdots\\
        g_1(y_L)\sqrt{\nu_Ly_L^{\alpha_0}} & g_2(y_L)\sqrt{\nu_Ly_L^{\alpha_0}} & \cdots & g_m(y_L)\sqrt{\nu_Ly_L^{\alpha_0}}
    \end{pmatrix}.
\end{equation}
The dot product of any two columns of~$A$ approximates the weighted inner product in~$L^2_{\alpha_0}(0,1)$:
\begin{equation}\label{eq:weighted-inner-product}
    \langle g_i,g_j\rangle=\int_0^1s^{\alpha_0}\,g_i(s)\,g_j(s)\dd s \approx \sum_{l=1}^L\nu_l\,y_l^{\alpha_0}\,g_i(y_l)\,g_j(y_l) = \sum_{l=1}^L A_{li}\,A_{lj}.
\end{equation}
This approximation is accurate because each function is resolved on every panel by a degree-$(p_L-1)$ interpolant, and the $p_L$-point Gauss--Legendre rule is exact for polynomials of degree~$2p_L-1$.

To construct an orthonormal basis approximating every column of~$A$ to tolerance~$\tau$,
we compute the singular value decomposition~$A=U\Sigma V^{\mathsf T}$ and discard singular values~$\Sigma_{kk}\le\tau\,\Sigma_{11}$, yielding a rank-$r$ approximation of~$A$.
The basis~$\{\psi_k\}_{k=1}^r$ is given by
\begin{equation}\label{eq:gcq-basis}
    \psi_k(s) = \frac{1}{\Sigma_{kk}}\sum_{j=1}^m V_{jk}\,g_j(s),\qquad k=1,\dots,r.
\end{equation}
The truncated~$L\times r$ matrix~$U_{:,1:r}$ takes the form
\begin{equation}\label{eq:truncated-U}
    U_{:,1:r}=\begin{pmatrix}
        \psi_1(y_1)\sqrt{\nu_1y_1^{\alpha_0}} & \psi_2(y_1)\sqrt{\nu_1y_1^{\alpha_0}} & \cdots & \psi_r(y_1)\sqrt{\nu_1y_1^{\alpha_0}}\\
        \psi_1(y_2)\sqrt{\nu_2y_2^{\alpha_0}} & \psi_2(y_2)\sqrt{\nu_2y_2^{\alpha_0}} & \cdots & \psi_r(y_2)\sqrt{\nu_2y_2^{\alpha_0}}\\
        \vdots & \vdots & & \vdots\\
        \psi_1(y_L)\sqrt{\nu_Ly_L^{\alpha_0}} & \psi_2(y_L)\sqrt{\nu_Ly_L^{\alpha_0}} & \cdots & \psi_r(y_L)\sqrt{\nu_Ly_L^{\alpha_0}}
    \end{pmatrix},
\end{equation}
a weighted discretization of the basis functions~$\psi_k$.

\paragraph{Nodes and weights selection}
To select the quadrature nodes~$\{x_i\}_{i = 1}^{r}$ from the large set $\{y_l\}_{l=1}^L$, we compute a column-pivoted QR factorization of~$(U_{:,1:r})^{\mathsf T}$ and take the node indices corresponding to the $r$ pivot columns.
For later efficiency in the BIE, in practice
we prevent small (near-edge) node values $x_i<\delta$, by using $U_{p_J+1:L,1:r}$ in place of $U_{:,1:r}$.
We then solve the Vandermonde-transpose system
\begin{equation}\label{eq:weight-system}
    \begin{pmatrix}
        \psi_1(x_1) & \psi_1(x_2) & \cdots & \psi_1(x_r)\\
        \psi_2(x_1) & \psi_2(x_2) & \cdots & \psi_2(x_r)\\
        \vdots & \vdots & & \vdots\\
        \psi_r(x_1) & \psi_r(x_2) & \cdots & \psi_r(x_r)
    \end{pmatrix}
    \begin{pmatrix} W_1\\ W_2\\ \vdots\\ W_r \end{pmatrix}
    =\begin{pmatrix}
        \sum_{l=1}^L\nu_l\,y_l^{\alpha_0}\,\psi_1(y_l)\\
        \sum_{l=1}^L\nu_l\,y_l^{\alpha_0}\,\psi_2(y_l)\\
        \vdots\\
        \sum_{l=1}^L\nu_l\,y_l^{\alpha_0}\,\psi_r(y_l)
    \end{pmatrix}
    \approx\begin{pmatrix}
        \int_0^1s^{\alpha_0}\psi_1(s)\dd s\\
        \int_0^1s^{\alpha_0}\psi_2(s)\dd s\\
        \vdots\\
        \int_0^1s^{\alpha_0}\psi_r(s)\dd s
    \end{pmatrix}.
\end{equation}
By construction, the weights~$W_1,\dots,W_r$ integrate~$s^{\alpha_0}\psi_k(s)$ for~$k=1,\dots,r$ as accurately as the panel quadrature.
Since every~$g_j$ is represented in~$\operatorname{span}\{\psi_k\}_{k=1}^r$ to tolerance~$\tau$, setting the GCQ weights to~$w_i=W_i\,x_i^{-\alpha_0}$ gives
\begin{equation}\label{eq:gcq-accuracy}
    \sum_{i=1}^r w_i\,x_i^{q_j}
    = \sum_{i=1}^r W_i\,g_j(x_i)
    \approx \int_0^1 s^{\alpha_0}\,g_j(s)\dd s
    = \int_0^1 s^{q_j}\dd s, \qquad j=1,\dots,m,
\end{equation}
so the resulting rule~$\{(x_i,w_i)\}_{i=1}^r$ integrates every member of~$\mathcal F$ to tolerance~$\tau$.

Algorithm~\ref{alg:gcq} summarizes the construction,
and a numerical example is given in~\ref{sec:gcq-example}.

\begin{algorithm}[!htbp] %
\caption{Weighted generalized Chebyshev quadrature (GCQ) for singular function families}\label{alg:gcq}
\begin{algorithmic}[1]
\Input Family of powers $\{q_j\}_{j=1}^m$, tolerance~$\tau$, and panel orders~$p_L$ and~$p_J$
\Output Quadrature nodes and weights~$\{(x_i,w_i)\}_{i=1}^r$; basis functions~$\{\psi_k\}_{k=1}^r$
\State %
Let $\alpha_0=\min_jq_j$, and set the shifted power function family $g_j(s)=s^{q_j-\alpha_0}$ for~$j=1,\dots,m$
\State Choose~$\delta$ such that~$\delta^{1+q_c}\sim\tau$, apply the $p_J$-point Gauss--Jacobi rule on~$(0,\delta]$ for the weight~$s^{\alpha_0}$
\State Adaptively subdivide~$[\delta,1]$ until Eq.~\eqref{eq:panel-resolution} holds on every panel
\State Collect the nodes~$y_l$ and weights~$\nu_l$, $l=1,\dots,L$
\State Construct the $L\times m$ matrix~$A$ by Eq.~\eqref{eq:sample-matrix}, compute the SVD~$A=U\Sigma V^{\mathsf T}$, and select the numerical rank $r$ so that~$\Sigma_{rr}>\tau\,\Sigma_{11} \ge \Sigma_{r + 1, r+1}$
\State Construct the basis functions~$\psi_k$ by Eq.~\eqref{eq:gcq-basis}, $k=1,\dots,r$
\State Compute the column-pivoted QR factorization of the columns of~$(U_{:,1:r})^{\mathsf T}$
with~$y_l\in[\delta,1]$, with pivots~$\pi_1,\dots,\pi_r$, and set~$x_i\gets y_{\pi_i}$
\State Solve the Vandermonde-transpose system~\eqref{eq:weight-system} for~$W_i$, $i=1,\dots,r$
\State $w_i\gets W_i\,x_i^{-\alpha_0}$, $i=1,\dots,r$
\State \Return $\{(x_i,w_i)\}_{i=1}^r$, $\{\psi_k\}_{k=1}^r$
\end{algorithmic}
\end{algorithm}

\subsection{1D interpolation using weighted GCQ bases}\label{sec:gcq-interpolation}

The basis~$\{\psi_k\}_{k=1}^r$ allows a interpolant for 1D functions $\sigma(s)$
in the family.
Given samples $\sigma(x_i)$, $i=1,\dots,r$, the interpolant is
\begin{equation}\label{eq:gcq-interpolant}
  \sigma_h(s)=s^{\alpha_0}\sum_{k=1}^r a_k\,\psi_k(s),\qquad
  \mbox{ with }
  \sigma_h(x_i)=\sigma(x_i),\quad i=1,\dots,r.
\end{equation}
The coefficients~${\bf a}:=(a_1,\dots,a_r)^{\mathsf T}$ are given by the solution of the square linear system
\begin{equation}
    \begin{pmatrix}
        \psi_1(x_1) & \psi_2(x_1) & \cdots & \psi_r(x_1)\\
        \psi_1(x_2) & \psi_2(x_2) & \cdots & \psi_r(x_2)\\
        \vdots & \vdots & & \vdots\\
        \psi_1(x_r) & \psi_2(x_r) & \cdots & \psi_r(x_r)
    \end{pmatrix}
    \begin{pmatrix} a_1\\ a_2\\ \vdots\\ a_r \end{pmatrix}
    =\begin{pmatrix}
        x_1^{-\alpha_0}\sigma(x_1)\\
        x_2^{-\alpha_0}\sigma(x_2)\\
        \vdots\\
        x_r^{-\alpha_0}\sigma(x_r)
    \end{pmatrix}.
\end{equation}
We write this system as~$\Psi_x {\bf a}=\bigl(x_i^{-\alpha_0}\sigma(x_i)\bigr)_{i=1}^r$, where~$(\Psi_x)_{ik}=\psi_k(x_i)$ are the elements of the Vandermonde matrix, the transpose of \eqref{eq:weight-system}.
We solve it using an LU factorization of~$\Psi_x$, precomputed for each edge.
To evaluate the cardinal functions at an arbitrary ordinate $s$, we use the transposed LU factors to
solve~$\Psi_x^{\mathsf T}\widehat{\ell}(s)=(\psi_k(s))_{k=1}^r$, then set~$\ell_j(s)=(s/x_j)^{\alpha_0}\widehat{\ell}_j(s)$.
The interpolant reproduces any $\sigma \in \operatorname{span}(\mathcal F)$ to an error controlled
by~$\tau$, since $\{s^{\alpha_0}\psi_k\}_{k=1}^r$ represents~$\mathcal F$ to tolerance~$\tau$.

\section{Nyström discretization with GCQ}\label{sec:nystrom}

In this section, we incorporate the edge-specific GCQ rules of Section~\ref{sec:gcq} into a Nystr\"om discretization of the BIE \eqref{eq:bie} for a polyhedral geometry.
We begin with a brief review of the Nystr\"om method and describe the surface discretization.
Then we describe the discretization of the integral operator~$D^{\mathsf T}$, and the evaluation of near-field interactions by adaptive integration against the GCQ-based density interpolant.
Finally, we summarize the complete algorithm and estimate its computational cost.

\subsection{Surface discretization}\label{sec:panel-quadrature}

We discretize \eqref{eq:bie} by the Nystr\"om method~\cite{Atkinson1997,Kress2014}, which approximates the integral operator by numerical quadrature and collocates the equation at the quadrature nodes.
For this purpose, we partition the interface~$\Gamma$ into planar quadrilateral panels and assign a tensor-product quadrature rule to each panel.
Each panel is chosen small engouh that opposite sides do not both lie on edges.
In each parameter direction, we assign the corresponding GCQ rule if a side lies on an edge, and the $p$-point Gauss--Legendre (GL) rule otherwise.
Thus, a panel carries GL$\times$GL, GCQ$\times$GL, or GCQ$\times$GCQ rules depending on whether zero, one, or two of its sides lie on edges.

\begin{figure}[t]
    \centering
    \includegraphics[width=\linewidth]{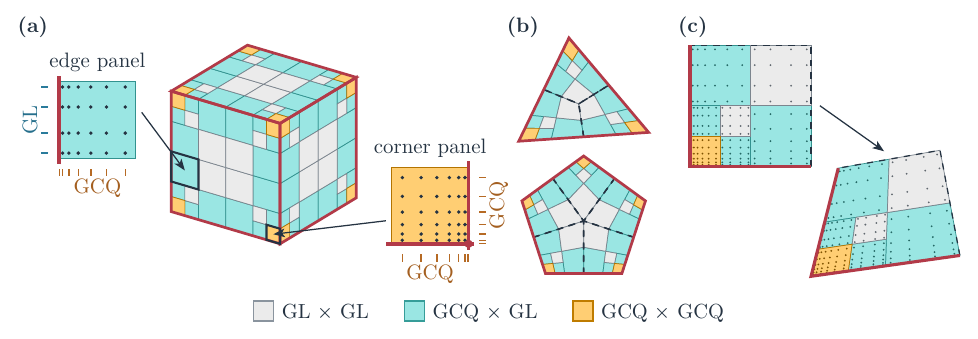}
    \caption{Surface discretization with GCQ and GL rules.
    (a) The unit cube, and its discretization into planar panels, with the GCQ$\times$GL and GCQ$\times$GCQ rules on the edge and corner panels, respectively.
    (b) A triangular and a pentagonal face split into quadrilaterals, each graded toward its corner.
    (c) The bilinear map from the unit square to a general quadrilateral.}
    \label{fig:planar-quad}
\end{figure}

To construct such a partition on a convex polygonal face, we split it into quadrilaterals by connecting its edge midpoints to its centroid, as illustrated in Fig.~\ref{fig:planar-quad}(a,b).
Nonconvex faces are first split into convex pieces.
On each quadrilateral panel, the tensor-product quadrature rule is mapped bilinearly from the unit square~$[0,1]^2$ (Fig.~\ref{fig:planar-quad}(c)).
Because this map is linear along each parameter line,
the power-law form of the edge singularity is preserved, and the GCQ rule applies directly.

We next describe the panel refinement strategy.
While the edge singularities are already resolved by the GCQ rules, the density at a corner has its own singularity~\cite{CostabelDaugeNicaise1999,HuaLaiXieZhang2026}, which can involve a more negative power than
the edges, and is resolved by neither the GCQ nor the GL rules.
We therefore refine toward the corners by splitting a panel into $2\times 2$ children
until the maximum side length
of the corner panels is below a prescribed~$h_{\min}$.
The quadrature rule of each child panel is assigned again by its position relative to the edges.
For example, on the cube in Fig.~\ref{fig:planar-quad}(a), refining a corner panel produces a smaller corner panel with GCQ$\times$GCQ, two edge panels with GCQ$\times$GL, and an interior panel with GL$\times$GL.
Note that a panel touching a corner could carry a GCQ$\times$GCQ, GCQ$\times$GL, or GL$\times$GL rule depending on how many of its sides lie on edges, as illustrated in Sec.~\ref{sec:screened-eri}.
In addition, when the right-hand side~$b=\partial_{n}u_\inc$ varies rapidly, panels are also adaptively subdivided until~$b$ is resolved to tolerance~$\tau$ (as in \cite[\S2.3.1]{GaoRosnerKayeBarnett2026}).

The resulting set of panels from the discretization is denoted by~$\mathcal{P}$.
On each panel~$P\in\mathcal{P}$, the quadrature nodes and weights are denoted by~$\V{x}_P = \{x_i\}_{i=1}^{N_P}$ and~$\V{w}_P = \{w_i\}_{i=1}^{N_P}$, with~$N_P$ the number of nodes on~$P$.
The union of nodes and weights on all panels is denoted as~$\V{x}_{\mathcal{P}}$ and~$\V{w}_{\mathcal{P}}$, with the total number of nodes~$N = \sum_{P\in\mathcal{P}} N_P$.

\begin{remark}[Corner-related error]\label{rem:corner-error}
  With the discretization above, a heuristic for the error in the far-field potential is
    \begin{equation}
        \mathcal{E}_{\text{far}} = \mathcal O(\tau + h_{\min}^{2+\alpha_c}),
    \end{equation}
    where $\alpha_c > -1$
    is the smallest leading exponent of the density singularities taken across all corners.
    We justify this as follows.
    The first term is simply the tolerance expected for face and edge panels far from corners.
    On a corner panel~$P_c$ the density is $\sigma = \mathcal O(\rho^{\alpha_c})$, where $\rho$ is the distance to the corner.
    For a distant target, the kernel~$G$ is smooth and bounded on~$P_c$, so using on-surface polar coordinates at the corner, the contribution of~$P_c$ is, for some constant $C$,
    \begin{equation}
        \int_{P_c} \abs{G(x)\,\sigma(x)} \dd x \le C \int_0^{h_{\min}} \rho^{\alpha_c}\,\rho\dd\rho = \mathcal O(h_{\min}^{2+\alpha_c}).
    \end{equation}
\end{remark}

\subsection{Operator discretization}\label{sec:operator-discretization}

With quadrature nodes~$\V{x}_{\mathcal{P}}$ and weights~$\V{w}_{\mathcal{P}}$, the unknowns are the density values~$\V{\sigma} = \{\sigma(x_i)\}_{i=1}^N$. 
Then collocating Eq.~\eqref{eq:bie} at every node gives the linear system
\begin{equation}\label{eq:nystrom-discretization}
    (\M{\Lambda} + \M{D}^{\mathsf T}) \V{\sigma} = -\V{b},
\end{equation}
where~$\M{\Lambda}$ is a diagonal matrix with entries~$\Lambda_{ii} = \lambda(x_i)$,
$\M{D}^{\mathsf T}$ is the $N\times N$ matrix discretizing $D^{\mathsf T}$, and $\V{b}$ is the vector of~$\partial_{n}u_\inc(x_i)$ at all interface nodes.
The operator is a sum of the contributions over source panels~$P\in\mathcal{P}$,
\begin{equation}\label{eq:DT_P}
    (D^{\mathsf T}\sigma)(x) = \sum_{P\in\mathcal{P}} (D^{\mathsf T}_{P}\sigma)(x),\qquad (D^{\mathsf T}_{P}\sigma)(x) = \int_{P} K(x, y)\,\sigma(y)\dd S_y.
\end{equation}
Its corresponding~$N\times N_P$ discretized block~$\M{D}^{\mathsf T}_P$ maps the density values~$\V{\sigma}_P$ at the nodes of~$P$ to approximations of~$D^{\mathsf T}_P\sigma$ (the normal derivatives of the single-layer potential) at all nodes.
We construct~$\M{D}^{\mathsf T}_P$ row by row in a way that depends on the target location $x_i$ relative to~$P$.

If~$x_i$ lies on a panel coplanar with~$P$, including~$P$ itself, then~$K(x_i,y)=0$ for all~$y\in \V{x}_{\mathcal{P}}$, and the $i$th row of~$\M{D}^{\mathsf T}_P$ vanishes.
Otherwise, we classify~$x_i$ as far from or near to~$P$, according to whether the quadrature rule of~$P$ integrates~$K(x_i, y)\,\sigma(y)$ to the prescribed tolerance~$\tau$.
We use a simple heuristic based on $\operatorname{dist}(x_i,P):=\min_{y\in P}\abs{x_i-y}$.
Then $x_i$ is {\em far} from~$P$ if~$\operatorname{dist}(x_i,P)>\kappa L_P$, where~$L_P$ is the longer side of~$P$; otherwise it is {\em near}.
In practice, we use~$\kappa=2$, which guarantees at least 12 digits of accuracy for densities in all of our experiments.
By constructing a $k$-d tree~\cite{Bentley1975} or a ball tree~\cite{Omohundro1989} for the nodes and panels, all near node--panel pairs can be identified in~$\mathcal O(N\log N)$ time.

If~$x_i$ is far from~$P$, applying the quadrature rule of~$P$ to Eq.~\eqref{eq:DT_P} at~$x=x_i$ gives the plain row
\begin{equation}\label{eq:dt-plain}
    (\M{D}^{\mathsf T,\mathrm{plain}}_{P})_{ij} = K(x_i, x_j)\,w_j, \qquad x_j \in P.
\end{equation}
The global product~$\M{D}^{\mathsf T,\mathrm{plain}}\V{\sigma}$ over all panels can be evaluated in~$\mathcal O(N)$ time by a fast multipole method without explicitly forming~$\M{D}^{\mathsf T,\mathrm{plain}}$.
If~$x_i$ is near~$P$, typically across a shared edge or corner, $K(x_i,y)$ is nearly singular in~$y$ and the plain row loses accuracy.
Here we approximate the integral in Eq.~\eqref{eq:DT_P} by replacing~$\sigma$ with its tensor-product interpolant~$\Pi_P\sigma$,
\begin{equation}\label{eq:dt-interpolated}
    (D^{\mathsf T}_{P} \sigma)(x_i) \approx \int_{P} K(x_i, y)\,(\Pi_P\sigma)(y)\dd S_y,
\end{equation}
where~$\Pi_P\sigma$ interpolates the nodal values~$\V{\sigma}_P$ using Legendre polynomials of degree less than~$p$ in each GL direction, and the singular basis~$\{s^{\alpha_0}\psi_k\}_{k=1}^{r}$ of Section~\ref{sec:gcq-interpolation} in each GCQ direction.
We then approximate Eq.~\eqref{eq:dt-interpolated} by adaptive 2D quadrature~\cite{GreengardONeilRachhVico2021,BremerGimbutas2013},
with the sole modification for GCQ$\times$GL and GCQ$\times$GCQ panels that child sub-panels touching an edge use that edge's GCQ rule instead of the GL rule (see~\ref{sec:singular-quadrature} for details).
Since~$\Pi_P\sigma$ depends linearly on~$\V{\sigma}_P$, this quadrature rule directly defines the~$i$th row of~$\M{D}^{\mathsf T}_P$.

In the end, we obtain
\begin{equation}\label{eq:dt-locally-corrected}
    \M{D}^{\mathsf T} = \M{D}^{\mathsf T,\mathrm{plain}} + \M{D}^{\mathsf T,\mathrm{corr}},
\end{equation}
where the correction~$\M{D}^{\mathsf T,\mathrm{corr}} = \M{D}^{\mathsf T} - \M{D}^{\mathsf T,\mathrm{plain}}$ is sparse, with nonzero elements only for near pairs of nodes and panels.
The structure is as in prior locally-corrected Nystr\"om quadrature schemes,
but with tensor-product GCQ edge rules baked into the interpolants and near-field adaptive corrections.

\subsection{Iterative solver and computational complexity}\label{sec:algorithm}

Given the above discretization, we solve the linear system~\eqref{eq:nystrom-discretization} using
GMRES~\cite{SaadSchultz1986} with a diagonal right preconditioner and a two-sided $L^2$ scaling,
as follows.

First, the diagonal entries of~$\M{\Lambda}$, given by \eqref{eq:lambda},
can vary by several orders of magnitude, giving a wide eigenvalue distribution and slow GMRES convergence.
To mitigate this, we apply~$\M{\Lambda}^{-1}$ as a simple
right preconditioner, yielding the preconditioned operator~$\M{I}+\M{D}^{\mathsf T}\M{\Lambda}^{-1}$.
Its spectrum clusters around~$1$, reducing the number of GMRES iterations~\cite{GaoRosnerKayeBarnett2026}.
Second, the GCQ nodes may be close to edges, and there is exponential clustering towards corners.
Without scaling, the Euclidean norm of the GMRES residual would be dominated by such nodes.
Following \cite{Bremer2012}, to remove this imbalance we scale both the unknowns and the equations by~$\M{W}^{1/2}$, where~$\M{W}$ is the diagonal matrix of quadrature weights~$\V{w}_{\mathcal{P}}$.
The norm of a scaled vector then approximates the~$L^2(\Gamma)$ norm of the function it samples,
\begin{equation}\label{eq:l2-scaling}
    \norm{\M{W}^{1/2}\V{f}}_2^2=\sum_{i=1}^N w_i\,f(x_i)^2\approx\int_\Gamma f(x)^2\dd S_x,
\end{equation}
so GMRES minimizes a residual norm consistent with the continuous equation.
Altogether, GMRES is applied to
\begin{equation}\label{eq:gmres-system}
    \M{W}^{1/2}\bigl(\M{\Lambda}+\M{D}^{\mathsf T}\bigr)\M{\Lambda}^{-1}\M{W}^{-1/2}\,\V{z}=-\M{W}^{1/2}\V{b},
    \qquad \V{\sigma}=\M{\Lambda}^{-1}\M{W}^{-1/2}\V{z}.
\end{equation}
Then with~$\V{\sigma}$ solved for, the potential at any target point~$x$ can be evaluated by~Eqs.~\eqref{eq:potential-decomposition} and~\eqref{eq:slp-representation}.

Algorithm~\ref{alg:solver} summarizes the complete solver.
Step~1 depends only on the local geometry and permittivities at each edge, so each GCQ rule is constructed once per edge type and reused across all panels along edges of that type.

\begin{algorithm}[!htbp]
\caption{GCQ-based Nystr\"om solver for the BIE \eqref{eq:bie} on a polyhedral interface}\label{alg:solver}
\begin{algorithmic}[1]
\Input Interface~$\Gamma$ and permittivities~$\{\eps_i\}_{i=0}^M$; incident potential~$u_\inc$; GL order~$p$; tolerance~$\tau$; corner panel size~$h_{\min}$; near-field parameter~$\kappa$
\Output Density values~$\V{\sigma}$, the quadrature nodes~$\V{x}_{\mathcal{P}}$ and weights~$\V{w}_{\mathcal{P}}$ on~$\Gamma$
\State For each edge type, compute the density powers~$\{\alpha_k\}$, form~$\mathcal F$ by Eq.~\eqref{eq:edge-family}, and construct its GCQ rule and basis by Algorithm~\ref{alg:gcq}
\State Partition~$\Gamma$ into quadrilateral panels and assign each panel's tensor-product rule from the edges on its sides
\State Refine dyadically toward corners to size~$h_{\min}$ and (if needed) subdivide panels to resolve~$b=\partial_n u_\inc$ to tolerance~$\tau$, yielding surface panels~$\mathcal{P}$, quadrature nodes~$\V{x}_{\mathcal{P}}$, and weights~$\V{w}_{\mathcal{P}}$
\State For each panel~$P\in\mathcal{P}$, identify all non-coplanar near target nodes~$x_i\in\V{x}_{\mathcal{P}}$. For each near pair~$(x_i,P)$, compute the~$i$th row of~$\M{D}^{\mathsf T}_P$ by Eq.~\eqref{eq:dt-interpolated} and assemble~$\M{D}^{\mathsf T,\mathrm{corr}}$ by subtracting Eq.~\eqref{eq:dt-plain}
\State Form~$\M{\Lambda}=\operatorname{diag}(\lambda(x_i))$, $\M{W}=\operatorname{diag}(\V{w}_{\mathcal{P}})$, and~$\V{b}=(\partial_n u_\inc(x_i))_{i=1}^N$. Solve Eq.~\eqref{eq:gmres-system} for~$\V{z}$ by GMRES, evaluating~$\M{D}^{\mathsf T,\mathrm{plain}}$ via the FMM and~$\M{D}^{\mathsf T,\mathrm{corr}}$ as a sparse matrix
\State $\V{\sigma}\gets\M{\Lambda}^{-1}\M{W}^{-1/2}\V{z}$
\State \Return $(\V{\sigma}, \V{x}_{\mathcal{P}}, \V{w}_{\mathcal{P}})$
\end{algorithmic}
\end{algorithm}

\paragraph{Computational complexity}

Here we discuss the cost of Algorithm~\ref{alg:solver}.
We find that to match the error of a $p$-node GL rule, the GCQ rule
needs around $r\approx 2p$ nodes. The upshot is that each panel 
carries~$\mathcal O(p^2)$ nodes, regardless of type.
Let~$N_0$ denote the number of nodes on the base mesh resolving the geometry and~$b$, and~$n_c$ the number of corners.
Dyadic refinement to panel size~$h_{\min}$ around each corner adds~$\mathcal O\bigl(n_c\,p^2 \log_2(1/h_{\min})\bigr)$ nodes.
By Remark~\ref{rem:corner-error}, achieving a far-field error~$\mathcal{E}_{\text{far}}$ requires~$h_{\min}^{2+\alpha_c}\sim\mathcal{E}_{\text{far}}$, so the total number of unknowns scales as
\begin{equation}\label{eq:n-scaling}
    N = N_0 + \mathcal O\bigl(n_c\,p^2 \log_2(1/h_{\min})\bigr)
      = N_0 + \mathcal O\biggl(\frac{n_c\,p^2}{2+\alpha_c}\log_2(1/\mathcal{E}_{\text{far}})\biggr).
\end{equation}

Since each panel has only a constant number of nearby non-coplanar panels, the near-field correction~$\M{D}^{\mathsf T,\mathrm{corr}}$ has~$\mathcal O(N)$ nonzero entries and is computed in~$\mathcal O(N)$ time, after identifying near pairs in a $\mathcal O(N\log N)$ setup time that is negligible in practice.
Each GMRES iteration performs one FMM evaluation of~$\M{D}^{\mathsf T,\mathrm{plain}}\V{\sigma}$ and one sparse matrix-vector product with~$\M{D}^{\mathsf T,\mathrm{corr}}$, both at~$\mathcal O(N)$ cost.
Because the preconditioned system~\eqref{eq:gmres-system} is well conditioned, the iteration count~$N_{\text{iter}}$ is small and nearly independent of~$h_{\min}$ (see Table~\ref{tab:pec-convergence}).
Hence the solver runs in~$\mathcal O(N_{\text{iter}}\,N)$ time, scaling linearly with~$N$ and only logarithmically with~$1/\mathcal{E}_{\text{far}}$.

\section{Numerical Results}\label{sec:numerical-results}

We evaluate the accuracy and efficiency of the proposed solver on three electrostatic benchmarks.
All computations use %
DielectricBIE.jl~\cite{biejl} in Julia~\cite{BezansonEtAl2017}, with PVFMM~\cite{MalhotraBiros2015} via SCTL~\cite{MalhotraSCTL} for fast multipole evaluations and Makie.jl~\cite{DanischKrumbiegel2021} for plotting.
Sections~\ref{sec:capacitance} and~\ref{sec:multi-material} run on a single compute node, and Section~\ref{sec:screened-eri} on 10 distributed nodes;
each node has two 48-core AMD EPYC 9474F processors and 1.5\,TB of RAM.
Unless stated otherwise, we set the GCQ cut-off $Q = 12$, and~$\tau = 10^{-12}$ for the GCQ construction, FMM tolerance~$10^{-12}$ and GMRES relative residual tolerance~$10^{-13}$.

\subsection{Capacitance of conducting polyhedra}\label{sec:capacitance}

We compute the capacitance of perfectly conducting polyhedra,
challenging engineering test-cases with an 80-year numerical history;
see \cite{HELSING2013445,BetckeHaberlPraetorius2019}
and references within.
Consider a connected bounded
conductor~$\Omega_1$ in vacuum with total charge~$q\neq 0$ and~$u_\inc=0$.
Letting~$\eps_1\to\infty$ in Eq.~\eqref{eq:lambda} gives~$\lambda=\tfrac12$ on~$\Gamma=\partial\Omega_1$, so Eq.~\eqref{eq:bie} together with the total-charge constraint yields the system for the single-layer density~$\sigma$,
\begin{equation}\label{eq:pec-charge-system}
    \Bigl(\tfrac12+D^{\mathsf T}\Bigr)\sigma=0,\qquad \int_\Gamma\sigma\dd S = q.
\end{equation}
Following~\cite[\S 6]{HELSING2013445} and~\cite[Lemma~4]{RachhGreengard2016}, we fold this constraint into the integral equation via the rank-one operator~$L$:
\begin{equation}\label{eq:pec-charge-system-constraint}
    \Bigl(\tfrac12+D^{\mathsf T}+L\Bigr)\sigma=\frac{q}{|\Gamma|},\qquad (Lf)(x):=\frac{1}{|\Gamma|}\int_\Gamma f\dd S,
\end{equation}
where~$|\Gamma|$ is the surface area of~$\Gamma$.
Discretizing Eq.~\eqref{eq:pec-charge-system-constraint} as in Section~\ref{sec:nystrom} gives the linear system
\begin{equation}\label{eq:pec-rank-one}
    \Bigl(\tfrac12\M{I}+\M{D}^{\mathsf T}+\M{L}\Bigr)\V{\sigma}=\frac{q}{|\Gamma|}\V{1},
\end{equation}
where~$\V{1}$ is the all-ones vector and~$\M{L}=\V{1}\V{w}_{\mathcal P}^{\mathsf T}/\sum_i w_i$ is a rank-one matrix.

\begin{remark}\label{rem:pec-rank-one} %
  It is well known that any solution of Eq.~\eqref{eq:pec-charge-system-constraint}
  solves Eq.~\eqref{eq:pec-charge-system}.
  Indeed, because 
  the single-layer potential~$u$ in Eq.~\eqref{eq:slp-representation} is harmonic in~$\Omega_1$,
  and the jump relation gives $(\tfrac12+D^{\mathsf T})\sigma=\partial_n u|_{\partial\Omega_1}$ from inside~$\Omega_1$, the divergence theorem yields~$L(\tfrac12+D^{\mathsf T})=0$.
    Since~$L$ leaves constant functions unchanged, applying~$L$ to Eq.~\eqref{eq:pec-charge-system-constraint} gives~$L\sigma=q/|\Gamma|$, i.e.,~$\int_\Gamma\sigma\dd S=q$, and substituting this back yields~$(\tfrac12+D^{\mathsf T})\sigma=0$.
\end{remark}

\begin{figure}[t]  %
    \centering
    \includegraphics[width=\linewidth]{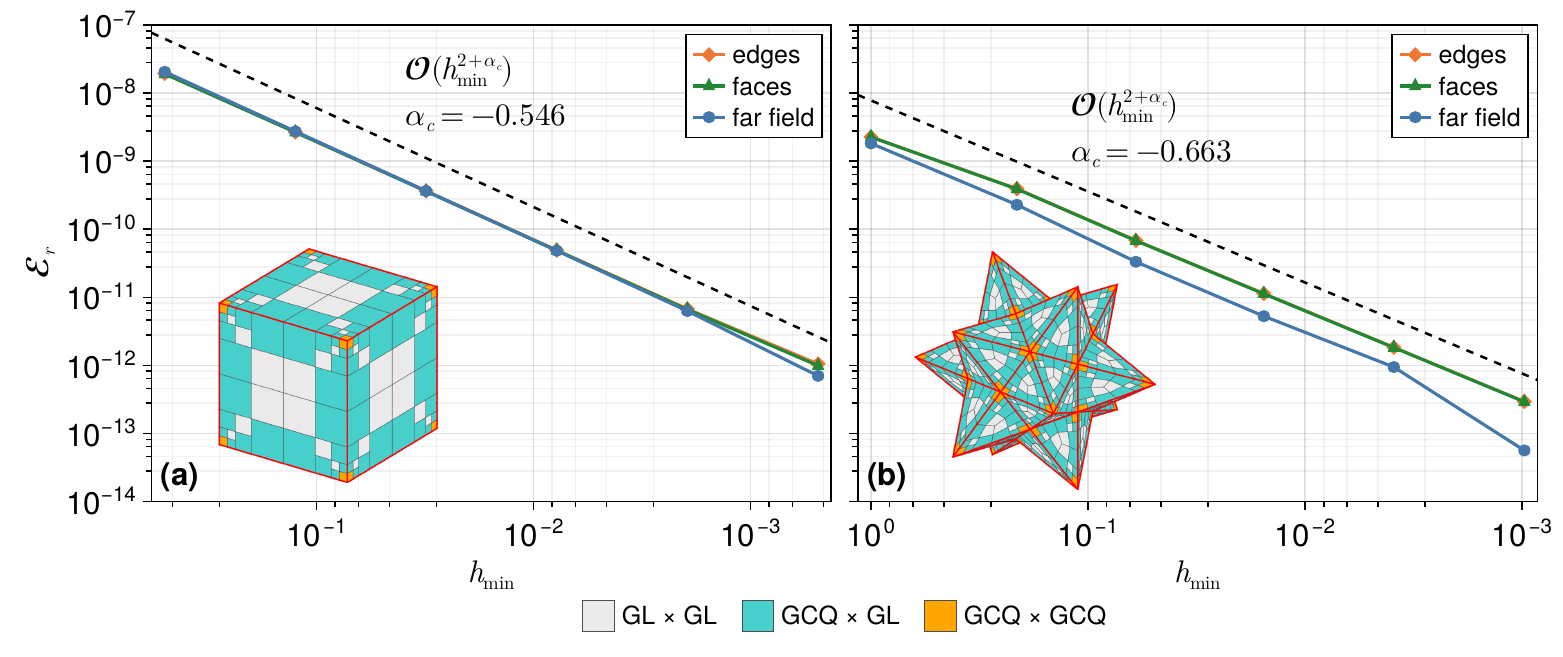}
    \caption{Relative potential errors near edges, near faces, and in the far field, versus~$h_{\min}$ for (a) the PEC unit cube and (b) the PEC stellated dodecahedron, for the capacitance problem.
      Dashed lines show predicted rates.}
    \label{fig:pec-probes}
\end{figure}

\begin{figure}[t] %
    \centering
    \includegraphics[width=\linewidth]{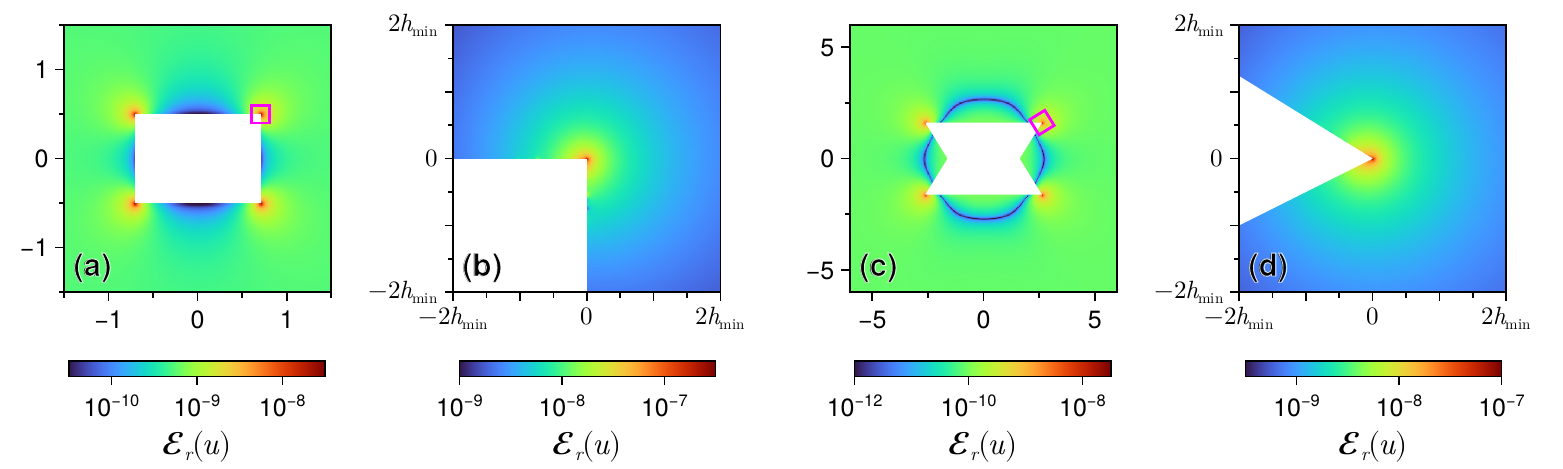}
    \caption{Relative potential error~$\mathcal E_r(u)$ outside (a, b) the unit cube ($h_{\min}=3.1\times10^{-2}$) and (c, d) the stellated dodecahedron ($h_{\min}=6.0\times10^{-2}$) at~$p=12$: (a, c) cross-sections through corners ($x=y$ and $z=0$); (b, d) zoom within~$\pm2h_{\min}$ of a corner/spike tip, corresponding to the boxes in (a, c).}
    \label{fig:pec-corner-zoom}
\end{figure}

We consider two geometries: the unit cube (the most famous benchmark),
and the stellated dodecahedron, as shown in the insets of Fig.~\ref{fig:pec-probes}.
The stellated dodecahedron is formed by attaching a right pentagonal pyramid with lateral edges of length~$2$ to each of the~$12$ faces of a regular dodecahedron of edge length~$\sqrt5-1$, yielding~$12$ convex corners and~$20$ non-convex corners.
We first solve Eq.~\eqref{eq:pec-rank-one} for both geometries with~$p=12$, refining toward the corners down to~$h_{\min}=1.2\times10^{-4}$ and~$9.8\times10^{-4}$, respectively.
The GCQ construction gives~$r=21$ quadrature nodes on the edges of the cube and~$r=22$ and~$19$ on the two edge types of the stellated dodecahedron.
We then evaluate the potential~$u$ at three sets of target points: (i) near the edges, (ii) near the faces, and (iii) in the far field.
The relative potential error at these points is plotted against $h_{\min}$ in Fig.~\ref{fig:pec-probes}, showing convergence at the predicted rates.
Even without any refinement, the error far from corners is already below~$10^{-7}$, and all cases converge at the rate~$2+\alpha_c$ as predicted in Remark~\ref{rem:corner-error}, where~$\alpha_c$ is the leading (convex) corner singularity exponent~\cite{HuaLaiXieZhang2026}.
Fig.~\ref{fig:pec-corner-zoom} plots the relative potential error~$\mathcal E_r(u)$ on planes slicing
through the corners, confirming that the error is localized within a region of size~$\mathcal O(h_{\min})$ around each corner, and thus directly controlled by corner refinement.

We next compute the capacitance~$C=q/(4\pi V)$, where~$V$ is the constant potential on the conductor.
We evaluate two ways to compute this:
\begin{equation}\label{eq:capacity-potential-energy}
    C_V=\frac{q}{4\pi\,u(x_0)}\quad (x_0\in\Omega_1);
    \qquad\qquad
    C_E=\frac{q^2}{8\pi\,E(\sigma)},\quad
    E(\sigma)=\frac12 \int_\Gamma\sigma\,u\dd S,
\end{equation}
where $E(\sigma)$ is the electrostatic self-energy of the density $\sigma$ generating $u$.
Because~$u=V$ is constant inside~$\Omega_1$ and on~$\Gamma$, then $C_V=C_E=C$ for $\sigma$ the true density.
Numerically, we set $q=1$, evaluate~$u(x_0)$ at the center of the conductor, and compute~$E(\sigma)$ using the surface quadrature
\begin{equation}\label{eq:energy-quadrature}
    E(\sigma)\approx\frac12\sum_{i=1}^N w_i\,\sigma(x_i)\,u(x_i) = \frac12\sum_{i=1}^N w_i\,\sigma(x_i)\, (S \sigma)(x_i),
\end{equation}
where~$S$ is the single-layer operator given by restricting Eq.~\eqref{eq:slp-representation} to $\Gamma$.
Its discretization~$\M{S}$ is constructed using the singular and near-singular quadratures described in~\ref{sec:singular-quadrature}.

\begin{figure}[t]
    \centering
    \includegraphics[width=\linewidth]{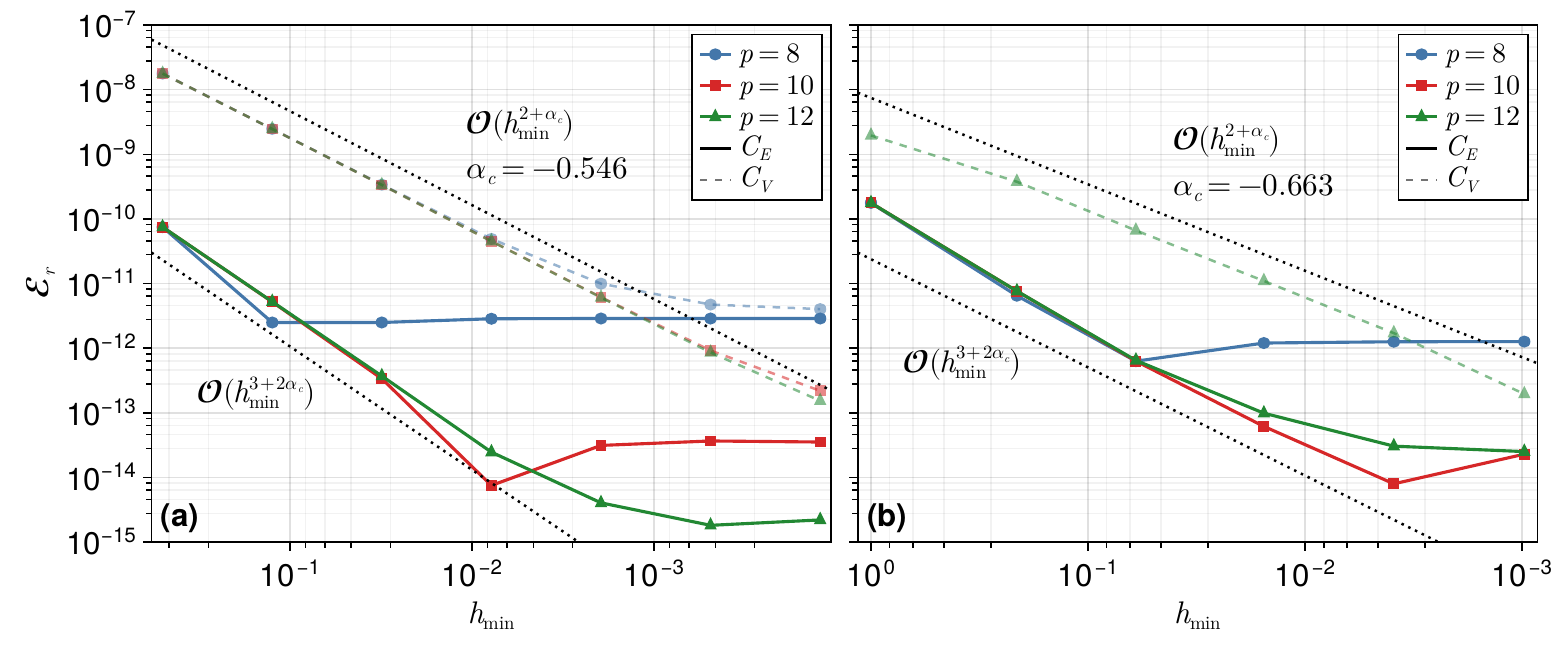}
    \caption{Relative capacitance error versus~$h_{\min}$ for (a) the unit cube and (b) the stellated dodecahedron ($p=8,10,12$). Solid lines: $C_E$; dashed lines: $C_V$; dotted lines: predicted rates.}
    \label{fig:pec-capacity}
\end{figure}

Fig.~\ref{fig:pec-capacity} shows the capacitance convergence,
and Table~\ref{tab:pec-convergence} the single-node compute times.
As predicted, $C_V$ converges at the far-field rate~$2+\alpha_c$, yet~$C_E$ converges at
the faster rate $3+2\alpha_c$ (see Remark~\ref{rem:capacity-error}).
The results are measured against a reference computed with~$p=14$, $Q=20$, and~$\tau=10^{-14}$ at~$h_{\min}=2.4\times10^{-4}$.
At~$p=8$ and~$10$, $C_E$ plateaus near~$3\times10^{-12}$ and~$3\times10^{-14}$ due to the unrefined panels away from the corners; at~$p=12$, $C_E$ reaches~$2.2\times10^{-15}$ for the cube with $N=197{,}208$, and reaches~$2.5\times10^{-14}$ for the stellated dodecahedron with $N=1{,}245{,}600$.
Iteration counts stay nearly constant as the mesh is refined, as expected for a second-kind BIE.
Table~\ref{tab:cube-published} compares with published cube capacitances, where our error of~$2.2\times10^{-15}$, computed in under 20 s, is more accurate than the best reported value to date.
The authors of the latter \cite{HELSING2013445}
claimed an error of $10^{-13}$, but in fact (we now know) achieved $3.0\times10^{-15}$.
We also go well beyond this by computing a reference value~$C_{\rm ref}$ accurate to~$20$ digits,
using the GCQ scheme in quadruple precision, as described in~\ref{sec:cube-reference}.
For the stellated dodecahedron, our (double-precision)
reference computation gives~$C_{\rm ref}=2.2211595481172$, estimated to be accurate to~$13$--$14$ digits from a self-convergence check.

\begin{table}[t]
    \centering
    \small
    \setlength{\tabcolsep}{3pt}
    \begin{tabular}{lrrrrrrcrr}
    \hline
    & $h_{\min}$ & $N$ & $N_{\mathrm{gl}\times\mathrm{gl}}$ & $N_{\mathrm{gcq}\times\mathrm{gl}}$ & $N_{\mathrm{gcq}\times\mathrm{gcq}}$ & $N_{\rm iter}$ & $\mathcal{E}_r(C_E)$ & $t_{\text{setup}}$ & $t_{\text{solve}}$ \\
    \hline
    cube & $3.1\times10^{-2}$ & 72792 & 13824 & 48384 & 10584 & 27 & $3.7\times10^{-13}$ & 0.4 & 6.2 \\
     & $2.0\times10^{-3}$ & 135000 & 27648 & 96768 & 10584 & 28 & $4.1\times10^{-15}$ & 1.5 & 10.6 \\
     & $1.2\times10^{-4}$ & 197208 & 41472 & 145152 & 10584 & 29 & $2.2\times10^{-15}$ & 2.7 & 15.7 \\
    \hline
    stellated & $2.1\times10^{-1}$ & 312480 & 51840 & 181440 & 79200 & 35 & $7.7\times10^{-12}$ & 3.5 & 17.5 \\
     & $1.5\times10^{-2}$ & 779040 & 155520 & 544320 & 79200 & 39 & $9.9\times10^{-14}$ & 12.4 & 49.6 \\
     & $9.8\times10^{-4}$ & 1245600 & 259200 & 907200 & 79200 & 41 & $2.5\times10^{-14}$ & 23.9 & 87.0 \\
    \hline
    \end{tabular}
    \caption{Accuracy and wall times (seconds) for~$C_E$ at~$p=12$ on the unit cube and stellated dodecahedron. $N_{\mathrm{gl}\times\mathrm{gl}}$, $N_{\mathrm{gcq}\times\mathrm{gl}}$, and $N_{\mathrm{gcq}\times\mathrm{gcq}}$ list node counts per panel type; $t_{\text{setup}}$ covers meshing and the near-field corrections, and $t_{\text{solve}}$ covers GMRES.}
    \label{tab:pec-convergence}
\end{table}

\begin{remark}[Convergence rates of $C_V$ vs $C_E$] \label{rem:capacity-error} %
  Let the numerically computed density be $\tilde\sigma = \sigma+e$, where we expect the error $e$
  to be dominated by unresolved corner panels.
  By Remark~\ref{rem:corner-error}, the total charge error is $q(e) = \mathcal O(h_{\min}^{2+\alpha_c})$.
  Because~$x_0$ lies away from the corners, the induced error in~$u(x_0)$ is linear in~$e$,
  so~$C_V(\tilde\sigma) - C = \mathcal O(h_{\min}^{2+\alpha_c})$.
  However, for $C_E$, symmetry of the single-layer operator $S$, and~$u=V$ on~$\Gamma$, give
    \[
        E(\tilde\sigma)=E(\sigma)+Vq(e)+E(e),
        \]
    noting~$E(\sigma)=\tfrac12 qV$.
    Substituting this into~$C_E$ cancels the linear error term:
    \begin{equation}\label{eq:capacity-energy-error}
        C_E(\tilde\sigma) = C\Bigl(1 - \frac{2E(e)}{qV}\Bigr) + \mathcal O\bigl(\|e\|^3\bigr).
    \end{equation}
    The self-energy of~$e$ over panels of size~$h_{\min}$ scales as~$E(e)=\mathcal O\bigl((h_{\min}^{2+\alpha_c})^2/h_{\min}\bigr)=\mathcal O(h_{\min}^{3+2\alpha_c})$, a strictly faster convergence rate than for $C_V$.
\end{remark}

\begin{table}[t]
    \centering
    \small
    \resizebox{\linewidth}{!}{
        \begin{tabular}{lllc}
        \hline
        Reference & Method & Reported Value & $\mathcal{E}_r$ \\
        \hline
        Mascagni, Simonov~\cite{MASCAGNI2004465} (2004) & random walk on the boundary & $0.6606780$ & $2.3\times10^{-7}$ \\
        Mukhopadhyay, Majumdar~\cite{MUKHOPADHYAY2006} (2006) & boundary elements (NEBEM) & $0.6606746$ & $5.4\times10^{-6}$ \\
        Helsing, Perfekt~\cite{HELSING2013445} (2013) & RCIP & $0.66067815409957$ & $3.0\times10^{-15}$ \\
        Betcke et al.~\cite{BetckeHaberlPraetorius2019} (2019) & adaptive Galerkin BEM & $0.6606774253$ & $1.1\times10^{-6}$ \\
        This work & GCQ, double precision & $0.6606781540995665$ & $2.2\times10^{-15}$ \\
        \hline
        $C_{\rm ref}$ (\ref{sec:cube-reference}) & GCQ, quadruple precision & $0.66067815409956799916$ & $\sim 10^{-20}$ \\
        \hline
        \end{tabular}
    }
    \caption{Relative error of published unit-cube capacitance values against~$C_{\rm ref}$.}
    \label{tab:cube-published}
\end{table}

\subsection{Polarization of composite dielectric polyhedra}\label{sec:multi-material}

\begin{figure}[t]
    \centering
    \includegraphics[width=\linewidth]{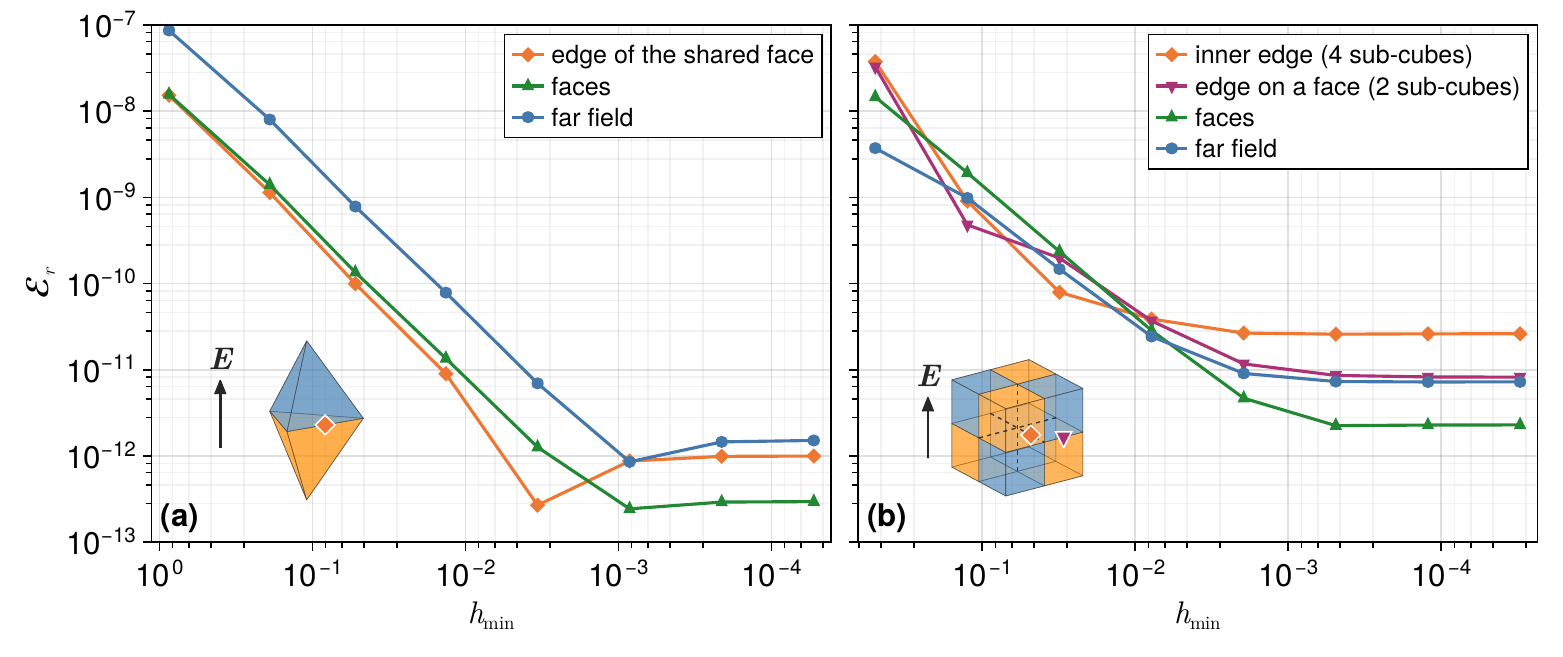}
    \caption{Relative errors in the induced potential near junction edges, near faces, and in the far field versus~$h_{\min}$ for (a) two tetrahedra sharing a face and (b) a checkerboard cube.
    Geometries are shown in the insets, where blue and orange regions have permittivities~$\eps_1=10$ and~$\eps_2=2$, respectively.}
    \label{fig:dielectric-probes}
\end{figure}

We
next study composite dielectric polyhedra in a uniform external field~$u_\ext=-z$.
We consider two multi-material geometries, each involving permittivities~$\eps_1=10$ and~$\eps_2=2$, as shown in the insets of Fig.~\ref{fig:dielectric-probes}.
The first is two regular tetrahedra of edge length~$\sqrt3$ sharing a face, and the second is the cube~$[-1,1]^3$ partitioned into eight unit sub-cubes in a checkerboard pattern.
We fix~$p=12$ and refine toward the corners down to~$h_{\min}=5.3\times10^{-5}$ (tetrahedra) and~$3.1\times10^{-5}$ (cube).

We measure the relative error of the induced potential at distance~$\delta=0.05$ near the junction edges, on both sides of all faces, and at far-field points with~$r=6$.
The results are compared against a reference solution with~$p=14$, $Q=16$, and~$\tau=10^{-14}$ on finer meshes with $h_{\min}=3.3\times10^{-6}$ and~$7.6\times10^{-6}$, respectively.
Fig.~\ref{fig:dielectric-probes} shows the convergence of the potential.
Even without corner refinement, both geometries are already resolved to~$7$ digits at points far from the corners, with $h_{\min}=0.87$ and~$0.5$, respectively.
Under corner refinement, the errors decay rapidly and level off near~$10^{-12}$ for both cases.

We also compute the polarizability~$\alpha_{zz}=\int_\Gamma z\,\sigma\dd S$, evaluated directly using the surface quadrature.
In Table~\ref{tab:dielectric-polarizability}, $\alpha_{zz}$ achieves a relative error of~$4.2\times10^{-14}$ in~$41$\,s for the tetrahedra and~$1.1\times10^{-13}$ in~$157$\,s for the cube, with~$36$--$39$ GMRES iterations independent of~$h_{\min}$.

\begin{table}[t]
    \centering
    \small
    \setlength{\tabcolsep}{4pt}
    \begin{tabular}{lrrrrrrcrr}
    \hline
    & $h_{\min}$ & $N$ & $N_{\mathrm{gl}\times\mathrm{gl}}$ & $N_{\mathrm{gcq}\times\mathrm{gl}}$ & $N_{\mathrm{gcq}\times\mathrm{gcq}}$ & $N_{\rm iter}$ & $\mathcal{E}_r(\alpha_{zz})$ & $t_{\text{setup}}$ & $t_{\text{solve}}$ \\
    \hline
    tetrahedra & $5.2\times10^{-2}$ & 68724 & 12096 & 45792 & 10836 & 38 & $1.9\times10^{-10}$ & 2.0 & 10.7 \\
     & $3.4\times10^{-3}$ & 126612 & 24192 & 91584 & 10836 & 38 & $2.0\times10^{-12}$ & 2.7 & 22.2 \\
     & $2.1\times10^{-4}$ & 184500 & 36288 & 137376 & 10836 & 39 & $4.2\times10^{-14}$ & 5.9 & 34.8 \\
    \hline
    checkerboard & $3.1\times10^{-2}$ & 436752 & 82944 & 290304 & 63504 & 36 & $1.4\times10^{-10}$ & 6.1 & 36.6 \\
     & $2.0\times10^{-3}$ & 810000 & 165888 & 580608 & 63504 & 37 & $2.0\times10^{-12}$ & 13.9 & 86.7 \\
     & $1.2\times10^{-4}$ & 1183248 & 248832 & 870912 & 63504 & 37 & $1.1\times10^{-13}$ & 24.9 & 132.4 \\
    \hline
    \end{tabular}
    \caption{Accuracy and wall times (seconds) for~$\alpha_{zz}$ at~$p=12$ on the two composite geometries of Fig.~\ref{fig:dielectric-probes}, against the references ($\alpha_{zz}=2.5551264571$ and~$13.748807309$, respectively); $t_{\text{setup}}$ covers meshing and the near-field corrections, and $t_{\text{solve}}$ covers GMRES.}
    \label{tab:dielectric-polarizability}
\end{table}

\subsection{Screened electron repulsion integrals in a heterogeneous dielectric environment}\label{sec:screened-eri}

Finally, we compute screened electron repulsion integrals (ERIs)~\cite{cramer2013essentials}
from a Coulomb engineering application, following our previous work~\cite{GaoRosnerKayeBarnett2026}.
The desired ERIs are defined as
\begin{equation}\label{eq:eri}
    V_{ijkl} = \iint \rho_{ij}(x) \, G(x, y) \,\rho_{kl}(y) \dd x\dd y = \int \phi_{ij}(y) \, \rho_{kl}(y) \dd y,\qquad x, y\in\R^3,
\end{equation}
where each $\rho_{ij}(x) = \varphi_i^*(x)\varphi_j(x)$ is an orbital pair volume density formed from given localized orbitals~$\{\varphi_i\}_{i=1}^{N_o}$, $G$ is the Green's function of the heterogeneous dielectric environment, and~$\phi_{ij}$ is the physical potential induced by~$\rho_{ij}$.
The full ERI tensor~$V_{ijkl}$ has~$N_o^4$ entries.
However, because the orbitals are localized, only~$N_\rho = \mathcal O(N_o)$ pair densities~$\rho_{ij}$ are non-negligible, reducing the total number required to~$\mathcal O(N_o^2)$.

We consider a three-dielectric polyhedral domain modeling a graphene cuboid contacting a Si/SiO$_2$ heterojunction.
The heterojunction consists of two $270\times270\times270$~\AA{} cubes with relative permittivities of $11.9$ for Si and $3.9$ for SiO$_2$.
The graphene has thickness corresponding to three graphene layers, and is represented by a $43\times44\times9$~\AA{} slab with effective relative permittivity $\epsilon_{\mathrm{slab}}=2.4$~\cite{PhysRevLett.106.236805}.
We focus on orbitals in the central graphene layer, which includes~$N_\rho = 2{,}623$ localized pair densities inside the slab.
For each~$\rho_{ij}$, we obtain the corresponding potential~$\phi_{ij}$ by
evaluating $u_\inc$ via \eqref{eq:incident-potential},
solving Eq.~\eqref{eq:bie}, and then evaluating the ERIs via Eq.~\eqref{eq:eri}.
For other details, see \cite{GaoRosnerKayeBarnett2026}.

\begin{figure}[t]
    \centering
    \includegraphics[width=\linewidth]{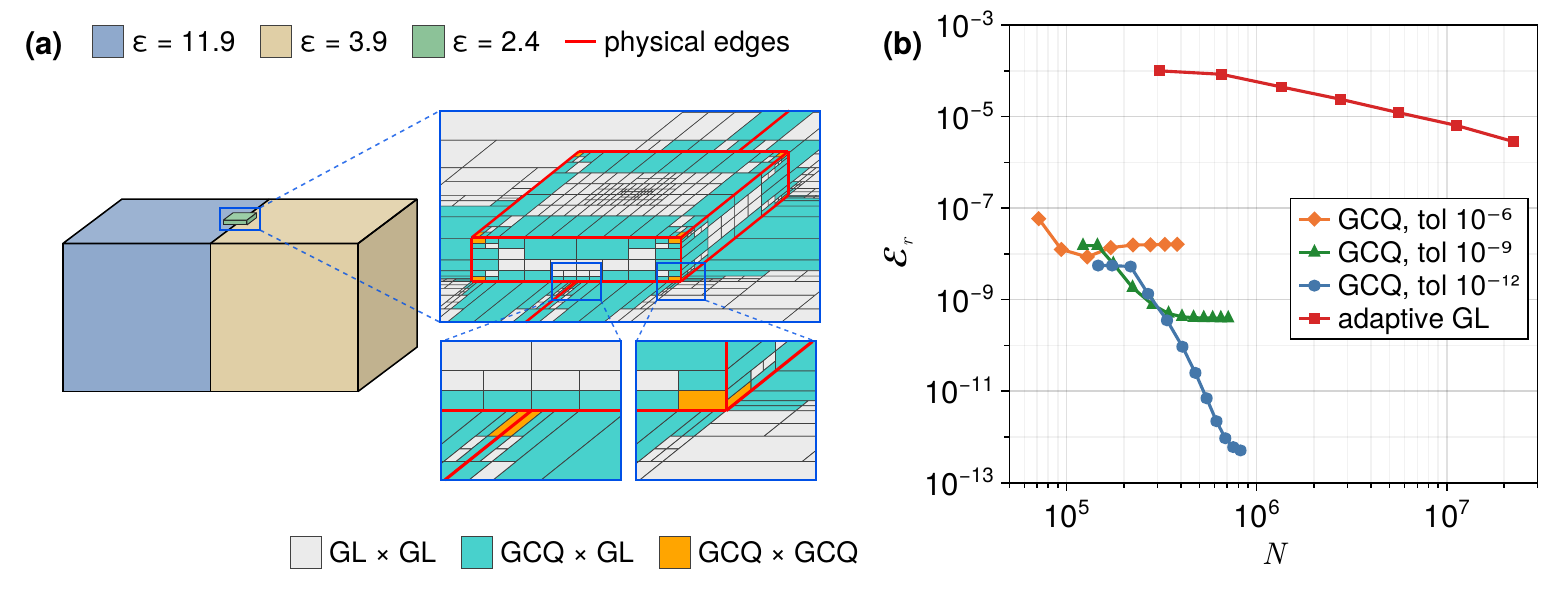}
    \caption{Screened ERIs at a dielectric triple junction. (a) Graphene slab straddling a Si/SiO$_2$ interface, with insets zooming on the mesh around the slab and at vertices where panels of different rules meet. (b) Relative error in the on-site interaction~$V_{1111}$ versus~$N$, comparing GCQ with adaptive GL~\cite{GaoRosnerKayeBarnett2026}.}
    \label{fig:triple-junction}
\end{figure}

Fig.~\ref{fig:triple-junction}(a) shows the mesh around the graphene slab and the Si/SiO$_2$ interface; as noted in Sec.~\ref{sec:panel-quadrature}, the insets illustrate how panels near vertices carry different rules depending on which sides lie on edges.
Fig.~\ref{fig:triple-junction}(b) compares the convergence of~$V_{1111}$ against the adaptive GL method of~\cite{GaoRosnerKayeBarnett2026}, where $V_{1111}$ is the self-interaction of an electron at the center of the graphene slab.
The GCQ runs use~$Q=12$ and tolerances~$\tau=10^{-6}$, $10^{-9}$ and~$10^{-12}$; the reference uses~$p=14$, $Q=20$, $\tau=10^{-14}$ and~$h_{\min}=0.03125$\,\AA{}.
Adaptive GL with $p=6$ converges slowly, reaching an error of~$2.8\times10^{-6}$ at~$2.2\times10^7$ unknowns.
In contrast, GCQ with $p=12$ and~$\tau=10^{-6}$ reaches~$1.3\times10^{-8}$ at~$h_{\min}=64$\,\AA{} with only~$9.4\times10^4$ unknowns.
With~$\tau=10^{-12}$ the error decays rapidly until reaching the tolerance floor, and achieves~$5.1\times10^{-13}$ at~$h_{\min}=0.0625$\,\AA{} with~$821{,}928$ unknowns.

\begin{table}[!htbp]
    \centering
    \small
    \setlength{\tabcolsep}{4pt}
    \begin{tabular}{lrrrrrrr}
        \hline
         & $N$ & prepare & solve & eval & total & node-h & $\max|\Delta V|$ (eV) \\
        \hline
        GCQ (this work) & $126{,}784$ & $3.0$ & $11.4$ & $25.5$ & $39.9$ & $6.7$ & $8.9\times10^{-5}$ \\
        adaptive GL~\cite{GaoRosnerKayeBarnett2026} & $1{,}350{,}288$ & $1.0$ & $64.5$ & $47.4$ & $112.9$ & $18.8$ & $3.4\times10^{-4}$ \\
        \hline
    \end{tabular}
    \caption{
        Wall-clock time (min) by stage: \textit{prepare} for data loading and meshing, \textit{solve} for GMRES solves, and \textit{eval} for evaluation of Eq.~\eqref{eq:eri}. Total node-hours across~$10$ nodes. Maximum absolute error~$\max|\Delta V|$ against GCQ at tolerance~$10^{-8}$ for the~$2{,}623^2$ ERI tensor.
    }
    \label{tab:triple-junction-vijkl}
\end{table}

Table~\ref{tab:triple-junction-vijkl} compares the full~$2{,}623^2$ ERI computation on~$10$ distributed nodes.
For the GCQ approach, we set~$p=12$, tolerance~$10^{-6}$, and~$h_{\min}=64$\,\AA{}, while for adaptive GL we use~$p=6$, tolerance~$10^{-5}$, and~$h_{\min}=0.0625$\,\AA{}.
GCQ requires~$126{,}784$ unknowns, which is more than~$10\times$ fewer than adaptive GL, which requires~$1{,}350{,}288$ unknowns.
Meanwhile, GCQ improves the maximum absolute error from~$3.4\times10^{-4}$\,eV to~$8.9\times10^{-5}$\,eV, a~$3.8\times$ reduction.
For the per-stage wall-clock time, GCQ accelerates the \textit{solve} and \textit{eval} stage by~$5.7\times$ and~$1.9\times$, respectively.
Overall, GCQ completes the full tensor in $6.7$\,node hours compared with $18.8$\,node hours for adaptive GL, reducing the total wall-clock time of this large-scale calculation by~$2.8\times$.

\section{Conclusion}\label{sec:conclusion}

We have presented an efficient high-order Nystr\"om solver for second-kind boundary integral formulations of
3D electrostatic problems on polyhedra with piecewise-constant permittivities and/or conductors.
This multi-domain Laplace transmission problem has many other physical interpretations and applications.
Our main contribution is high-order accurate resolution of edge singularities, without edge refinement,
using a weighted variant of generalized Chebyshev quadrature (GCQ) built automatically for the
real family of power-laws capturing the density singularity.
The powers are found via planar separation of variables for the potential, and numerical root-finding.
By using tensor-product combinations of GCQ and Gauss--Legendre rules on quadrilateral panels,
mesh refinement is needed only toward corners, and is thus quite cheap.
Across challenging benchmark problems, including classical conductor capacitance, composite dielectric polarizability, and screened electron repulsion integral calculations, the method approaches machine precision
while keeping GMRES iteration counts nearly constant, with a moderate number of unknowns that grows only
logarithmically with accuracy.

There are several directions for future work.
Extending the solver to more general piecewise-smooth curved surfaces with edges and corners will require singular quadrature for the adjoint double-layer operator, a routine generalization of the techniques in~\ref{sec:singular-quadrature}.
Some aspects pose more of a challenge: curved surfaces also demand universal GCQ rules for
continuously-varying edge angles, the handling of conical points, small edge and corner angles, cracks, etc.
Recalling Remark~\ref{r:GCQvsGGQ}, the number of unknowns could probably be yet reduced.
Our framework could be extended to other scalar PDEs, notably Helmholtz.
It is an open question whether the edge expansions can be so easily extracted
for the many other boundary conditions and layer-potential representations in use.
Vectorial PDEs such as Maxwell, Stokes, and elasticity, will also introduce complex powers,
although this need not be a roadblock.
We believe that the present approach is a useful step towards efficient high-order solvers for
piecewise constant-coefficient PDEs with complex engineering geometries.

\appendix

\section{Numerical example of power-law weighted GCQ construction}\label{sec:gcq-example}

\begin{figure}[t]
    \centering
    \includegraphics[width=\linewidth]{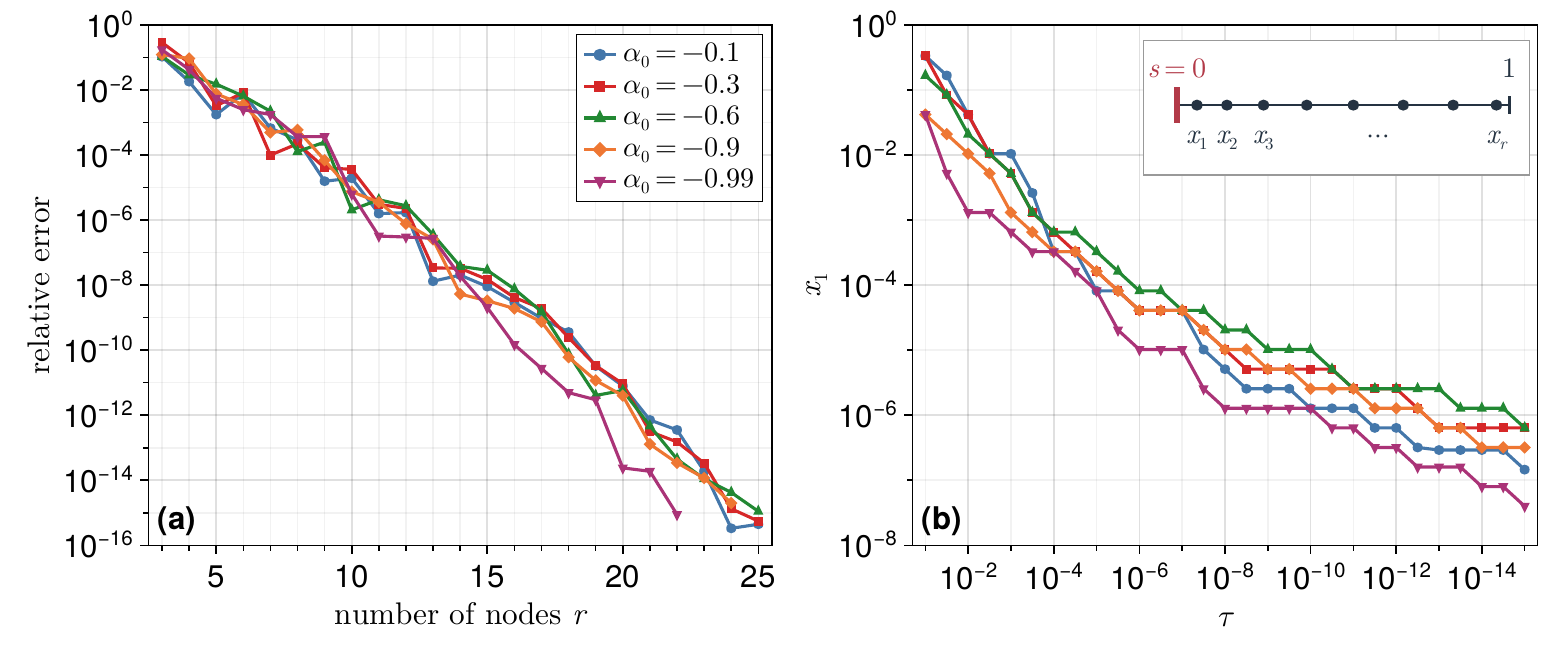}
    \caption{The GCQ for the family $\{s^{\alpha_0+j},s^{-\alpha_0+j},s^{j}\}$, including powers up to $Q=12$, for five choices of $\alpha_0$.
    (a) The largest relative error over the members plotted against the number of nodes $r$.
    (b) The smallest node $x_1$ plotted against the tolerance $\tau$; the inset sketches the sorted nodes $0<x_1<\dots<x_r$ on $[0,1]$.}
    \label{fig:gcq-quadrature}
\end{figure}

We demonstrate the GCQ construction for the family~$\{s^{\alpha_0+j},s^{-\alpha_0+j},s^{j}\}_{j\ge0}$, corresponding to the density powers of the four-material junction in Fig.~\ref{fig:junction-powers}(c), with~$\alpha_0$ ranging from~$-0.1$ to~$-0.99$.
We set a cut-off $Q=12$, giving~$38$ functions in~$\mathcal F$, and sweep the tolerance~$\tau$ from~$10^{-1}$ to~$10^{-15}$.
Fig.~\ref{fig:gcq-quadrature}(a) shows the largest relative error over the family as a function of the number of nodes~$r$.
The error decays exponentially and reaches about~$10^{-15}$ with~$22$ to~$25$ nodes, at nearly the same rate for every~$\alpha_0$.
Fig.~\ref{fig:gcq-quadrature}(b) shows the smallest node~$x_1$ against~$\tau$.
The smallest node approaches the edge only slowly as the tolerance decreases, remaining around~$10^{-8}$ at~$\tau=10^{-15}$ for all~$\alpha_0$.
This guarantees that the nodes remain well separated from the edge, which is important for the stability of the Nystr\"om discretization discussed in Section~\ref{sec:nystrom}.
Overall, the weighted GCQ construction is accurate and robust across a wide range of leading powers~$\alpha_0$, even those very close to $-1$, rapidly achieving machine precision with a small number of nodes.

\section{Near-singular and singular quadrature for the $D^T$ and $S$ operators}\label{sec:singular-quadrature}

For a panel~$P$ parametrized by~$(u,v)\in[0,1]^2$, let~$u_m$ and~$v_n$ denote the quadrature nodes in the two coordinate directions.
The density interpolant in the nodal basis is
\begin{equation}
    (\Pi_P\sigma)(u,v)=\sum_{m,n}\sigma_{mn}\,\ell_m^{u}(u)\,\ell_n^{v}(v),
\end{equation}
where~$\sigma_{mn}=\sigma(y(u_m,v_n))$ is the density at the node, and~$\ell_m^{u}$ and~$\ell_n^{v}$ are the cardinal functions associated with~$u_m$ and~$v_n$, respectively.
In either coordinate direction, the cardinal function~$\ell_j$ interpolates the data~$\delta_{ij}$ at the quadrature nodes~$x_i$.
We use Lagrange interpolation for GL and the interpolant of Section~\ref{sec:gcq-interpolation} for GCQ.

\begin{figure}[t]
    \centering
    \includegraphics[width=\linewidth]{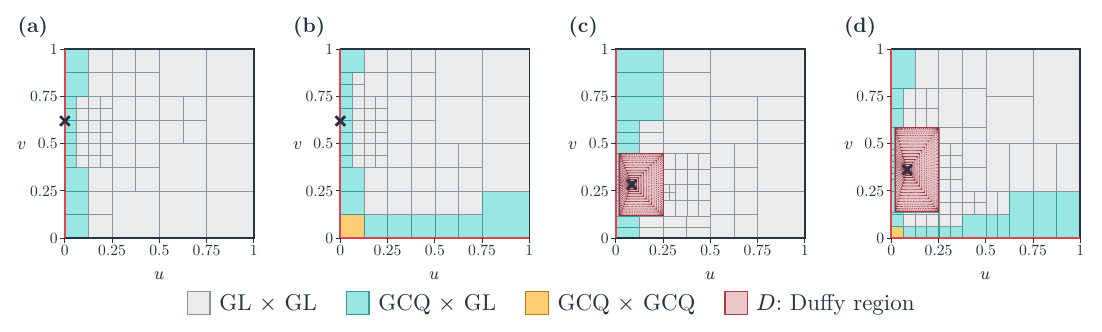}
    \caption{Adaptive quadrature of the single-layer operator on (a,c) a GCQ$\times$GL edge panel and (b,d) a GCQ$\times$GCQ vertex panel.
    In (a,b), the near-singular target lies~$0.1$ above the edge.
    In (c,d), the self-interaction target is on the panel.
    Red lines mark edges; crosses mark the targets or their projections.}
    \label{fig:near-field}
\end{figure}

For an off-panel target~$x$ near~$P$, let~$Q_{mn}(x)$ be the near-singular quadrature weight associated with the source node~$y(u_m,v_n)$.
With the single and double layer kernels~$G_0(x,y)$, we approximate the single-layer contribution of~$P$ by
\begin{equation}\label{eq:near-field-integral}
    \int_P G_0(x,y)\,\sigma(y)\dd S_y \approx \sum_{m,n}\sigma_{mn}\,Q_{mn}(x) =  \sum_{m,n}\sigma_{mn} \int_{[0,1]^2} G_0(x,y(u,v))\,\ell_m^{u}(u)\,\ell_n^{v}(v)\,J(u,v)\dd u\dd v,
\end{equation}
with surface Jacobian~$J(u,v)$.
We then compute the integrals in Eq.~\eqref{eq:near-field-integral} using adaptive quadrature.
We recursively subdivide~$[0,1]^2$ and apply a tensor-product rule on each leaf.
In a GCQ direction, we scale the~$r$-point GCQ rule to each subinterval that touches the edge.
All other subintervals use a~$p$-point GL rule.
Fig.~\ref{fig:near-field}(a,b) shows examples of the subdivision for GCQ$\times$GL and GCQ$\times$GCQ panels.

For a target~$x$ on~$P$, the double layer kernel vanishes, while the single-layer kernel is weakly singular.
We partition~$[0,1]^2$ into a local rectangle~$D$ around~$(u_0,v_0)$ and the remainder~$[0,1]^2\setminus D$.
The rectangle~$D$ initially spans~$[0,1]$ in each GL direction and~$[s_0/4, \,\min(3s_0,1)]$ in each GCQ direction with target coordinate~$s_0$.
If its physical aspect ratio exceeds~$2{:}1$, the longer side is shortened and centered at the target coordinate to restore a~$2{:}1$ ratio.
To cancel the kernel singularity on~$D$, we subdivide~$D$ into four triangles meeting at~$(u_0,v_0)$, apply the Duffy transform~\cite{Duffy1982} on each, and integrate with Gauss--Legendre rules using at least~$16$ radial points and at least~$32$ transverse points with a transverse sinh map~\cite{JohnstonElliott2005}.
The remainder~$[0,1]^2\setminus D$ is integrated with the adaptive quadrature described above, and Fig.~\ref{fig:near-field}(c,d) shows the resulting self-interaction quadrature on the same panels.

We benchmark the throughput of the near-singular and singular quadratures on the meshes of Sec.~\ref{sec:capacitance}, with GL order~$p=12$ and GCQ rules with~$r = 21$.
We count the number of pairs $(x, P)$ of targets and source panels that require the near-singular or singular quadrature, and report the throughput in targets per second.
The discretization is the same as that used in Fig.~\ref{fig:pec-corner-zoom}, where the number of unknowns is~$N=72{,}792$ for the unit cube and~$N=545{,}760$ for the stellated dodecahedron.
The correction is constructed to be accurate to~$10^{-12}$.

In Table~\ref{tab:quad-rate}, we report the throughput of the near-singular and singular quadratures for the single-layer operator~$\M{S}$ by type of source panel.
Across both geometries, near-singular evaluation is roughly one to two orders of magnitude faster than singular evaluation, and GCQ$\times$GCQ is about one order of magnitude slower than GL$\times$GL.
Both quadratures scale well to~$64$ threads, with a $23\times$--$59\times$ speedup.

\begin{table}[!htbp]
    \centering
    \small
    \setlength{\tabcolsep}{6pt}
    \begin{tabular}{llrrrr}
    \hline
    & & \multicolumn{2}{c}{near-singular} & \multicolumn{2}{c}{singular} \\
    & panel & 1 thread & 64 threads & 1 thread & 64 threads \\
    \hline
    cube & GL$\times$GL & 3.5e5 & 8.1e6 & 1.5e4 & 7.9e5 \\
     & GCQ$\times$GL & 1.5e5 & 5.1e6 & 5.0e3 & 2.9e5 \\
     & GCQ$\times$GCQ & 3.7e4 & 1.2e6 & 3.0e3 & 1.3e5 \\
    \hline
    stellated & GL$\times$GL & 2.5e5 & 8.5e6 & 1.2e4 & 7.0e5 \\
     & GCQ$\times$GL & 1.1e5 & 5.0e6 & 2.9e3 & 1.7e5 \\
     & GCQ$\times$GCQ & 2.8e4 & 1.3e6 & 1.5e3 & 8.0e4 \\
    \hline
    \end{tabular}
    \caption{Throughput (targets per second) of the near-singular and singular quadratures for the single-layer operator~$\M{S}$.}
    \label{tab:quad-rate}
\end{table}

Table~\ref{tab:near-throughput} reports the resulting throughput, defined as the number of nodes~$N$ divided by the wall time to form the near-field correction at all nodes.
It mainly depends on the number of near pairs per node, which for~$\M{D}^{\mathsf T}$ is about~$22$ on the cube and~$40$ on the stellated dodecahedron, and for~$\M{S}$ about~$37$ and~$58$.
In practice, reusing rows across geometrically equivalent target--panel pairs with identical quadrature rules accelerates~$\M{D}^{\mathsf T,\mathrm{corr}}$ and~$\M{S}^{\mathrm{corr}}$ on both geometries by about~$5\times$--$10\times$.

\begin{table}[!htbp]
    \centering
    \small
    \setlength{\tabcolsep}{6pt}
    \begin{tabular}{llrr}
    \hline
    & operator & 1 thread & 64 threads \\
    \hline
    cube & $\M{D}^{\mathsf T,\mathrm{corr}}$ & 6.1e3 & 1.1e5 \\
     & $\M{S}^{\mathrm{corr}}$ & 2.3e3 & 7.6e4 \\
    \hline
    stellated & $\M{D}^{\mathsf T,\mathrm{corr}}$ & 2.7e3 & 9.3e4 \\
     & $\M{S}^{\mathrm{corr}}$ & 1.2e3 & 4.2e4 \\
    \hline
    \end{tabular}
    \caption{Total throughput (nodes per second) of the near-field corrections~$\M{D}^{\mathsf T,\mathrm{corr}}$ and~$\M{S}^{\mathrm{corr}}$.}
    \label{tab:near-throughput}
\end{table}

\section{Reference capacitance of the unit cube}\label{sec:cube-reference}

To compute the reference capacitance~$C_{\rm ref}$ in Table~\ref{tab:cube-published}, we discretize and solve Eq.~\eqref{eq:pec-rank-one} entirely in double-double arithmetic~\cite{Dekker1971, DoubleFloats}, which provides about~$32$ significant digits (similar to quadruple precision).
For the PEC edges of the cube, we set~$Q = 20$ and~$\tau = 10^{-21}$, which produces a GCQ rule with~$r=37$ nodes that integrates every member of the density power family~$\mathcal F=\{s^{m/3}\}_{m=-1}^{3Q}$ to a relative error of~$4.5\times10^{-22}$.
For the surface discretization, we set the GL order to~$p=20$ and refine toward the corners down to~$h_{\min}=2^{-21}\approx4.8\times10^{-7}$, giving~$N=935{,}256$ nodes.

We directly solve the resulting linear system instead of using GMRES.
To make this affordable, we make use of the $48$-element symmetry group of the cube.
Let $\V{x}_o$ denote the set of distinct
images of a node $x_j$ under all group actions.
Since the system~\eqref{eq:pec-rank-one} is invariant under these symmetries, its solution takes a constant value~$\sigma_o$ on each~$\V{x}_o$.
We pick a representative node~$x_o\in\V{x}_o$ and sum the rows of~\eqref{eq:pec-rank-one} over all nodes in~$\V{x}_o$, giving the reduced linear system
\begin{equation}\label{eq:orbit-system}
    \sum_{o' = 1}^{N_o} M_{oo'}\, \sigma_{o'}=\frac{q}{|\Gamma|},\qquad M_{oo'}=\sum_{x_j\in \V{x}_o'}A_{o \,j},
\end{equation}
where~$N_o$ is the number of identical node sets.
This reduces the system from~$N=935{,}256$ unknowns to~$N_o=19{,}703$.
We solve Eq.~\eqref{eq:orbit-system} by LU factorization with partial pivoting in double-double arithmetic, then evaluate~$C_E$ from it in double-double arithmetic as in Section~\ref{sec:capacitance}.
The calculation takes about 5 hours on a workstation, 98\% of which is spent filling matrix elements.

The following self-convergence tests confirm the accuracy of~$C_E$.
Under corner refinement,~$C_E$ changes by~$8.1\times10^{-19}$ from~$h_{\min}=1.2\times10^{-4}$ and by~$4.1\times10^{-21}$ from~$h_{\min}=7.6\times10^{-6}$, decaying by a factor of about~$200$ per~$16$-fold refinement.
Meanwhile, increasing~$p$ to~$24$, raising~$Q$ to~$24$ with~$\tau=10^{-22}$, or increasing the near-field quadrature orders changes~$C_E$ by at most~$4\times10^{-23}$.
We therefore estimate~$C_{\rm ref}$ to be accurate to about~$21$ digits and report~$20$ digits in Table~\ref{tab:cube-published}.

\bibliographystyle{elsarticle-num-etal}
\bibliography{ref}

\begin{thebibliography}{10}
\expandafter\ifx\csname url\endcsname\relax
  \def\url#1{\texttt{#1}}\fi
\expandafter\ifx\csname urlprefix\endcsname\relax\def\urlprefix{URL }\fi
\expandafter\ifx\csname href\endcsname\relax
  \def\href#1#2{#2} \def\path#1{#1}\fi

\bibitem{HELSING2013445}
J.~Helsing, K.-M. Perfekt, On the polarizability and capacitance of the cube,
  Appl. Comput. Harmon. Anal. 34~(3) (2013) 445--468.
\newblock \href {https://doi.org/10.1016/j.acha.2012.07.006}
  {\path{doi:10.1016/j.acha.2012.07.006}}.

\bibitem{WangWhite2020}
M.~Wang, C.~Qian, J.~K. White, A.~C. Yucel, {VoxCap}: {FFT}-accelerated and
  {Tucker}-enhanced capacitance extraction simulator for voxelized structures,
  IEEE Trans. Microw. Theory Tech. 68~(12) (2020) 5154--5168.
\newblock \href {https://doi.org/10.1109/TMTT.2020.3022091}
  {\path{doi:10.1109/TMTT.2020.3022091}}.

\bibitem{BetckeHaberlPraetorius2019}
T.~Betcke, A.~Haberl, D.~Praetorius, Adaptive boundary element methods for the
  computation of the electrostatic capacity on complex polyhedra, J. Comput.
  Phys. 397 (2019) 108837.
\newblock \href {https://doi.org/10.1016/j.jcp.2019.07.036}
  {\path{doi:10.1016/j.jcp.2019.07.036}}.

\bibitem{SenturiaAluruWhite1997}
S.~D. Senturia, N.~R. Aluru, J.~White, Simulating the behavior of {MEMS}
  devices: Computational methods and needs, IEEE Comput. Sci. Eng. 4~(1) (1997)
  30--43.
\newblock \href {https://doi.org/10.1109/99.590854}
  {\path{doi:10.1109/99.590854}}.

\bibitem{PanchalHiptmair2022}
P.~Panchal, R.~Hiptmair, Electrostatic force computation with boundary element
  methods, SMAI J. Comput. Math. 8 (2022) 49--74.
\newblock \href {https://doi.org/10.5802/smai-jcm.79}
  {\path{doi:10.5802/smai-jcm.79}}.

\bibitem{TakumaTechaumnat2010}
T.~Takuma, B.~Techaumnat, Electric Fields in Composite Dielectrics and Their
  Applications, Power Systems, Springer, Dordrecht, 2010.
\newblock \href {https://doi.org/10.1007/978-90-481-9392-9}
  {\path{doi:10.1007/978-90-481-9392-9}}.

\bibitem{GaoRosnerKayeBarnett2026}
X.~Gao, M.~R{\"o}sner, J.~Kaye, A.~Barnett, A boundary integral method for
  computing electron repulsion integrals in heterogeneous dielectric
  environments (2026).
\newblock \href {http://arxiv.org/abs/2610.26745} {\path{arXiv:2610.26745}}.

\bibitem{CostabelDaugeNicaise1999}
M.~Costabel, M.~Dauge, S.~Nicaise, Singularities of {Maxwell} interface
  problems, ESAIM: Math. Model. Numer. Anal. 33~(3) (1999) 627--649.
\newblock \href {https://doi.org/10.1051/m2an:1999155}
  {\path{doi:10.1051/m2an:1999155}}.

\bibitem{claeys17}
X.~Claeys, R.~Hiptmair, E.~Spindler, Second kind boundary integral equation for
  multi-subdomain diffusion problems, Adv. Comput. Math. 43~(5) (2017)
  1075--1101.
\newblock \href {https://doi.org/10.1007/s10444-017-9517-0}
  {\path{doi:10.1007/s10444-017-9517-0}}.

\bibitem{GilsonSharpHonig1988}
M.~K. Gilson, K.~A. Sharp, B.~H. Honig, Calculating the electrostatic potential
  of molecules in solution: Method and error assessment, J. Comput. Chem. 9~(4)
  (1988) 327--335.
\newblock \href {https://doi.org/10.1002/jcc.540090407}
  {\path{doi:10.1002/jcc.540090407}}.

\bibitem{HolstSaied1993}
M.~Holst, F.~Saied, Multigrid solution of the {Poisson--Boltzmann} equation, J.
  Comput. Chem. 14~(1) (1993) 105--113.
\newblock \href {https://doi.org/10.1002/jcc.540140114}
  {\path{doi:10.1002/jcc.540140114}}.

\bibitem{BakerEtAl2001}
N.~A. Baker, D.~Sept, S.~Joseph, M.~J. Holst, J.~A. McCammon, Electrostatics of
  nanosystems: Application to microtubules and the ribosome, Proc. Natl. Acad.
  Sci. U.S.A. 98~(18) (2001) 10037--10041.
\newblock \href {https://doi.org/10.1073/pnas.181342398}
  {\path{doi:10.1073/pnas.181342398}}.

\bibitem{Jin2014}
J.-M. Jin, The Finite Element Method in Electromagnetics, 3rd Edition,
  Wiley-IEEE Press, 2014.

\bibitem{ChenZou1998}
Z.~Chen, J.~Zou, Finite element methods and their convergence for elliptic and
  parabolic interface problems, Numer. Math. 79~(2) (1998) 175--202.
\newblock \href {https://doi.org/10.1007/s002110050336}
  {\path{doi:10.1007/s002110050336}}.

\bibitem{HolstBakerWang2000}
M.~Holst, N.~Baker, F.~Wang, Adaptive multilevel finite element solution of the
  {Poisson--Boltzmann} equation {I}. {Algorithms} and examples, J. Comput.
  Chem. 21~(15) (2000) 1319--1342.
\newblock \href
  {https://doi.org/10.1002/1096-987X(20001130)21:15<1319::AID-JCC1>3.0.CO;2-8}
  {\path{doi:10.1002/1096-987X(20001130)21:15<1319::AID-JCC1>3.0.CO;2-8}}.

\bibitem{BabuskaRheinboldt1978}
I.~Babu{\v{s}}ka, W.~C. Rheinboldt, Error estimates for adaptive finite element
  computations, SIAM J. Numer. Anal. 15~(4) (1978) 736--754.
\newblock \href {https://doi.org/10.1137/0715049} {\path{doi:10.1137/0715049}}.

\bibitem{LeVequeLi1994}
R.~J. LeVeque, Z.~Li, The immersed interface method for elliptic equations with
  discontinuous coefficients and singular sources, SIAM J. Numer. Anal. 31~(4)
  (1994) 1019--1044.
\newblock \href {https://doi.org/10.1137/0731054} {\path{doi:10.1137/0731054}}.

\bibitem{BurmanEtAl2015}
E.~Burman, S.~Claus, P.~Hansbo, M.~G. Larson, A.~Massing, {CutFEM}:
  Discretizing geometry and partial differential equations, Int. J. Numer.
  Methods Eng. 104~(7) (2015) 472--501.
\newblock \href {https://doi.org/10.1002/nme.4823}
  {\path{doi:10.1002/nme.4823}}.

\bibitem{BaylissGunzburgerTurkel1982}
A.~Bayliss, M.~Gunzburger, E.~Turkel, Boundary conditions for the numerical
  solution of elliptic equations in exterior regions, SIAM J. Appl. Math.
  42~(2) (1982) 430--451.
\newblock \href {https://doi.org/10.1137/0142032} {\path{doi:10.1137/0142032}}.

\bibitem{MASCAGNI2004465}
M.~Mascagni, N.~A. Simonov, The random walk on the boundary method for
  calculating capacitance, J. Comput. Phys. 195~(2) (2004) 465--473.
\newblock \href {https://doi.org/10.1016/j.jcp.2003.10.005}
  {\path{doi:10.1016/j.jcp.2003.10.005}}.

\bibitem{FairweatherKarageorghis1998}
G.~Fairweather, A.~Karageorghis, The method of fundamental solutions for
  elliptic boundary value problems, Adv. Comput. Math. 9~(1--2) (1998) 69--95.
\newblock \href {https://doi.org/10.1023/A:1018981221740}
  {\path{doi:10.1023/A:1018981221740}}.

\bibitem{Atkinson1997}
K.~E. Atkinson, The Numerical Solution of Integral Equations of the Second
  Kind, Cambridge University Press, Cambridge, 1997.
\newblock \href {https://doi.org/10.1017/CBO9780511626340}
  {\path{doi:10.1017/CBO9780511626340}}.

\bibitem{Kress2014}
R.~Kress, Linear Integral Equations, 3rd Edition, Vol.~82 of Applied
  Mathematical Sciences, Springer, New York, 2014.
\newblock \href {https://doi.org/10.1007/978-1-4614-9593-2}
  {\path{doi:10.1007/978-1-4614-9593-2}}.

\bibitem{SauterSchwab2011}
S.~A. Sauter, C.~Schwab, Boundary Element Methods, Vol.~39 of Springer Series
  in Computational Mathematics, Springer, Berlin, Heidelberg, 2011.
\newblock \href {https://doi.org/10.1007/978-3-540-68093-2}
  {\path{doi:10.1007/978-3-540-68093-2}}.

\bibitem{CaninoEtAl1998}
L.~F. Canino, J.~J. Ottusch, M.~A. Stalzer, J.~L. Visher, S.~M. Wandzura,
  Numerical solution of the {Helmholtz} equation in {2D} and {3D} using a
  high-order {Nystr\"om} discretization, J. Comput. Phys. 146~(2) (1998)
  627--663.
\newblock \href {https://doi.org/10.1006/jcph.1998.6077}
  {\path{doi:10.1006/jcph.1998.6077}}.

\bibitem{BrunoKunyansky2001}
O.~P. Bruno, L.~A. Kunyansky, A fast, high-order algorithm for the solution of
  surface scattering problems: Basic implementation, tests, and applications,
  J. Comput. Phys. 169~(1) (2001) 80--110.
\newblock \href {https://doi.org/10.1006/jcph.2001.6714}
  {\path{doi:10.1006/jcph.2001.6714}}.

\bibitem{YingBirosZorin2004}
L.~Ying, G.~Biros, D.~Zorin, A kernel-independent adaptive fast multipole
  algorithm in two and three dimensions, J. Comput. Phys. 196~(2) (2004)
  591--626.
\newblock \href {https://doi.org/10.1016/j.jcp.2003.11.021}
  {\path{doi:10.1016/j.jcp.2003.11.021}}.

\bibitem{BremerGimbutas2013}
J.~Bremer, Z.~Gimbutas, On the numerical evaluation of the singular integrals
  of scattering theory, J. Comput. Phys. 251 (2013) 327--343.
\newblock \href {https://doi.org/10.1016/j.jcp.2013.05.048}
  {\path{doi:10.1016/j.jcp.2013.05.048}}.

\bibitem{KlocknerEtAl2013}
A.~Kl{\"o}ckner, A.~Barnett, L.~Greengard, M.~O'Neil, Quadrature by expansion:
  A new method for the evaluation of layer potentials, J. Comput. Phys. 252
  (2013) 332--349.
\newblock \href {https://doi.org/10.1016/j.jcp.2013.06.027}
  {\path{doi:10.1016/j.jcp.2013.06.027}}.

\bibitem{GreengardONeilRachhVico2021}
L.~Greengard, M.~O'Neil, M.~Rachh, F.~Vico, Fast multipole methods for the
  evaluation of layer potentials with locally-corrected quadratures, J. Comput.
  Phys. X 10 (2021) 100092.
\newblock \href {https://doi.org/10.1016/j.jcpx.2021.100092}
  {\path{doi:10.1016/j.jcpx.2021.100092}}.

\bibitem{GreengardRokhlin1987}
L.~Greengard, V.~Rokhlin, A fast algorithm for particle simulations, J. Comput.
  Phys. 73~(2) (1987) 325--348.
\newblock \href {https://doi.org/10.1016/0021-9991(87)90140-9}
  {\path{doi:10.1016/0021-9991(87)90140-9}}.

\bibitem{GreengardRokhlin1997}
L.~Greengard, V.~Rokhlin, A new version of the fast multipole method for the
  {Laplace} equation in three dimensions, Acta Numer. 6 (1997) 229--269.
\newblock \href {https://doi.org/10.1017/S0962492900002725}
  {\path{doi:10.1017/S0962492900002725}}.

\bibitem{MalhotraBiros2015}
D.~Malhotra, G.~Biros, {PVFMM}: A parallel kernel independent {FMM} for
  particle and volume potentials, Commun. Comput. Phys. 18~(3) (2015) 808--830.
\newblock \href {https://doi.org/10.4208/cicp.020215.150515sw}
  {\path{doi:10.4208/cicp.020215.150515sw}}.

\bibitem{JiangGreengard2025}
S.~Jiang, L.~Greengard, A dual-space multilevel kernel-splitting framework for
  discrete and continuous convolution, Commun. Pure Appl. Math. 78~(5) (2025)
  1086--1143.
\newblock \href {https://doi.org/10.1002/cpa.22240}
  {\path{doi:10.1002/cpa.22240}}.

\bibitem{afKlintebergEtAl2025}
L.~{af Klinteberg}, L.~Greengard, S.~Jiang, A.-K. Tornberg, Fast summation of
  {Stokes} potentials using a new kernel-splitting in the {DMK} framework, J.
  Comput. Phys. 559 (2026) 114892.
\newblock \href {https://doi.org/10.1016/j.jcp.2026.114892}
  {\path{doi:10.1016/j.jcp.2026.114892}}.

\bibitem{GaoGreengardJiang2026}
X.~Gao, L.~Greengard, S.~Jiang, An adaptive fast algorithm for periodic
  {Coulomb} lattice sums in arbitrary unit cells (2026).
\newblock \href {http://arxiv.org/abs/2606.28608} {\path{arXiv:2606.28608}}.

\bibitem{PhillipsWhite1997}
J.~R. Phillips, J.~K. White, A precorrected-{FFT} method for electrostatic
  analysis of complicated {3-D} structures, IEEE Trans. Comput.-Aided Des.
  Integr. Circuits Syst. 16~(10) (1997) 1059--1072.
\newblock \href {https://doi.org/10.1109/43.662670}
  {\path{doi:10.1109/43.662670}}.

\bibitem{Hackbusch1999}
W.~Hackbusch, A sparse matrix arithmetic based on {$\mathcal{H}$}-matrices.
  {Part I}: Introduction to {$\mathcal{H}$}-matrices, Computing 62~(2) (1999)
  89--108.
\newblock \href {https://doi.org/10.1007/s006070050015}
  {\path{doi:10.1007/s006070050015}}.

\bibitem{Bebendorf2000}
M.~Bebendorf, Approximation of boundary element matrices, Numer. Math. 86~(4)
  (2000) 565--589.
\newblock \href {https://doi.org/10.1007/PL00005410}
  {\path{doi:10.1007/PL00005410}}.

\bibitem{GreengardEtAl2009}
L.~Greengard, D.~Gueyffier, P.-G. Martinsson, V.~Rokhlin, Fast direct solvers
  for integral equations in complex three-dimensional domains, Acta Numer. 18
  (2009) 243--275.
\newblock \href {https://doi.org/10.1017/S0962492906410011}
  {\path{doi:10.1017/S0962492906410011}}.

\bibitem{HoGreengard2012}
K.~L. Ho, L.~Greengard, A fast direct solver for structured linear systems by
  recursive skeletonization, SIAM J. Sci. Comput. 34~(5) (2012) A2507--A2532.
\newblock \href {https://doi.org/10.1137/120866683}
  {\path{doi:10.1137/120866683}}.

\bibitem{HoYing2016}
K.~L. Ho, L.~Ying, Hierarchical interpolative factorization for elliptic
  operators: Integral equations, Commun. Pure Appl. Math. 69~(7) (2016)
  1314--1353.
\newblock \href {https://doi.org/10.1002/cpa.21577}
  {\path{doi:10.1002/cpa.21577}}.

\bibitem{Meixner1972}
J.~Meixner, The behavior of electromagnetic fields at edges, IEEE Trans.
  Antennas Propag. 20~(4) (1972) 442--446.
\newblock \href {https://doi.org/10.1109/TAP.1972.1140243}
  {\path{doi:10.1109/TAP.1972.1140243}}.

\bibitem{Kondratev1967}
V.~A. Kondrat'ev, Boundary value problems for elliptic equations in domains
  with conical or angular points, Tr. Mosk. Mat. Obs. 16 (1967) 209--292.

\bibitem{Dauge1988}
M.~Dauge, Elliptic Boundary Value Problems on Corner Domains: Smoothness and
  Asymptotics of Solutions, Vol. 1341 of Lecture Notes in Mathematics,
  Springer, Berlin, Heidelberg, 1988.
\newblock \href {https://doi.org/10.1007/BFb0086682}
  {\path{doi:10.1007/BFb0086682}}.

\bibitem{Grisvard1992}
P.~Grisvard, Singularities in Boundary Value Problems, Vol.~22 of Recherches en
  Math{\'e}matiques Appliqu{\'e}es, Masson and Springer-Verlag, Paris and
  Berlin, 1992.

\bibitem{CostabelDauge1993}
M.~Costabel, M.~Dauge, General edge asymptotics of solutions of second-order
  elliptic boundary value problems {I}, Proc. R. Soc. Edinb. Sect. A Math.
  123~(1) (1993) 109--155.
\newblock \href {https://doi.org/10.1017/S0308210500021272}
  {\path{doi:10.1017/S0308210500021272}}.

\bibitem{vonPetersdorffStephan1990}
T.~von Petersdorff, E.~P. Stephan, Regularity of mixed boundary value problems
  in {$\mathbb{R}^3$} and boundary element methods on graded meshes, Math.
  Methods Appl. Sci. 12~(3) (1990) 229--249.
\newblock \href {https://doi.org/10.1002/mma.1670120306}
  {\path{doi:10.1002/mma.1670120306}}.

\bibitem{HolmMaischakStephan2008}
H.~Holm, M.~Maischak, E.~P. Stephan, Exponential convergence of the {$h$--$p$}
  version {BEM} for mixed boundary value problems on polyhedrons, Math. Methods
  Appl. Sci. 31~(17) (2008) 2069--2093.
\newblock \href {https://doi.org/10.1002/mma.1009}
  {\path{doi:10.1002/mma.1009}}.

\bibitem{BrunoGarza2020}
O.~P. Bruno, E.~Garza, A {Chebyshev}-based rectangular-polar integral solver
  for scattering by geometries described by non-overlapping patches, J. Comput.
  Phys. 421 (2020) 109740.
\newblock \href {https://doi.org/10.1016/j.jcp.2020.109740}
  {\path{doi:10.1016/j.jcp.2020.109740}}.

\bibitem{HelsingOjala2008}
J.~Helsing, R.~Ojala, Corner singularities for elliptic problems: Integral
  equations, graded meshes, quadrature, and compressed inverse preconditioning,
  J. Comput. Phys. 227~(20) (2008) 8820--8840.
\newblock \href {https://doi.org/10.1016/j.jcp.2008.06.022}
  {\path{doi:10.1016/j.jcp.2008.06.022}}.

\bibitem{AndersenSolodukhov1978}
J.~B. Andersen, V.~Solodukhov, Field behavior near a dielectric wedge, IEEE
  Trans. Antennas Propag. 26~(4) (1978) 598--602.
\newblock \href {https://doi.org/10.1109/TAP.1978.1141899}
  {\path{doi:10.1109/TAP.1978.1141899}}.

\bibitem{VanBladel1985}
J.~Van~Bladel, Field singularities at metal-dielectric wedges, IEEE Trans.
  Antennas Propag. 33~(4) (1985) 450--455.
\newblock \href {https://doi.org/10.1109/TAP.1985.1143588}
  {\path{doi:10.1109/TAP.1985.1143588}}.

\bibitem{BressanGamba1994}
M.~Bressan, P.~Gamba, Analytical expressions of field singularities at the edge
  of four right wedges, IEEE Microw. Guided Wave Lett. 4~(1) (1994) 3--5.
\newblock \href {https://doi.org/10.1109/75.267676}
  {\path{doi:10.1109/75.267676}}.

\bibitem{TakumaKounoMatsuda1978}
T.~Takuma, T.~Kouno, H.~Matsuda, Field behavior near singular points in
  composite dielectric arrangements, IEEE Trans. Electr. Insul. EI-13~(6)
  (1978) 426--435.
\newblock \href {https://doi.org/10.1109/TEI.1978.298089}
  {\path{doi:10.1109/TEI.1978.298089}}.

\bibitem{Takuma1991}
T.~Takuma, Field behaviour at a triple junction in composite dielectric
  arrangements, IEEE Trans. Electr. Insul. 26~(3) (1991) 500--509.
\newblock \href {https://doi.org/10.1109/14.85123}
  {\path{doi:10.1109/14.85123}}.

\bibitem{ZARGARYAN1984120}
S.~S. Zargaryan, V.~G. Maz'ya, The asymptotic form of the solutions of the
  integral equations of potential theory in the neighbourhood of the corner
  points of a contour, J. Appl. Math. Mech. 48~(1) (1984) 120--124.
\newblock \href {https://doi.org/10.1016/0021-8928(84)90122-9}
  {\path{doi:10.1016/0021-8928(84)90122-9}}.

\bibitem{CostabelStephan1985}
M.~Costabel, E.~Stephan, A direct boundary integral equation method for
  transmission problems, J. Math. Anal. Appl. 106~(2) (1985) 367--413.
\newblock \href {https://doi.org/10.1016/0022-247X(85)90118-0}
  {\path{doi:10.1016/0022-247X(85)90118-0}}.

\bibitem{SerkhRokhlin2016}
K.~Serkh, V.~Rokhlin, On the solution of elliptic partial differential
  equations on regions with corners, J. Comput. Phys. 305 (2016) 150--171.
\newblock \href {https://doi.org/10.1016/j.jcp.2015.10.024}
  {\path{doi:10.1016/j.jcp.2015.10.024}}.

\bibitem{Serkh2019}
K.~Serkh, On the solution of elliptic partial differential equations on regions
  with corners {II}: Detailed analysis, Appl. Comput. Harmon. Anal. 46~(2)
  (2019) 250--287.
\newblock \href {https://doi.org/10.1016/j.acha.2017.05.001}
  {\path{doi:10.1016/j.acha.2017.05.001}}.

\bibitem{HuaLaiXieZhang2026}
W.~Hua, J.~Lai, B.~Xie, L.~Zhang, Singularity analysis of {Laplace} boundary
  integral equations on three-dimensional domains with corners (2026).
\newblock \href {http://arxiv.org/abs/2610.35664} {\path{arXiv:2610.35664}}.

\bibitem{Hoskins2018}
J.~Hoskins, On the numerical solution of transmission problems for the
  {Laplace} equation on polygonal domains, Tech. Rep. YALEU/DCS/TR-1543,
  Department of Computer Science, Yale University (2018).

\bibitem{HoskinsRachh2020}
J.~Hoskins, M.~Rachh, On the solution of {Laplace}'s equation in the vicinity
  of triple junctions, Pure Appl. Anal. 2~(2) (2020) 447--476.
\newblock \href {https://doi.org/10.2140/paa.2020.2.447}
  {\path{doi:10.2140/paa.2020.2.447}}.

\bibitem{GragliaLombardi2008}
R.~D. Graglia, G.~Lombardi, Singular higher order divergence-conforming bases
  of additive kind and moments method applications to {3D} sharp-wedge
  structures, IEEE Trans. Antennas Propag. 56~(12) (2008) 3768--3788.
\newblock \href {https://doi.org/10.1109/TAP.2008.2007390}
  {\path{doi:10.1109/TAP.2008.2007390}}.

\bibitem{NicaiseSandig1994a}
S.~Nicaise, A.-M. S{\"a}ndig, General interface problems---{I}, Math. Methods
  Appl. Sci. 17~(6) (1994) 395--429.
\newblock \href {https://doi.org/10.1002/mma.1670170602}
  {\path{doi:10.1002/mma.1670170602}}.

\bibitem{MalhotraBarnett2024}
D.~Malhotra, A.~Barnett, Efficient convergent boundary integral methods for
  slender bodies, J. Comput. Phys. 503 (2024) 112855.
\newblock \href {https://doi.org/10.1016/j.jcp.2024.112855}
  {\path{doi:10.1016/j.jcp.2024.112855}}.

\bibitem{MaRokhlinWandzura1996}
J.~Ma, V.~Rokhlin, S.~Wandzura, Generalized {Gaussian} quadrature rules for
  systems of arbitrary functions, SIAM J. Numer. Anal. 33~(3) (1996) 971--996.
\newblock \href {https://doi.org/10.1137/0733048} {\path{doi:10.1137/0733048}}.

\bibitem{BremerGimbutasRokhlin2010}
J.~Bremer, Z.~Gimbutas, V.~Rokhlin, A nonlinear optimization procedure for
  generalized {Gaussian} quadratures, SIAM J. Sci. Comput. 32~(4) (2010)
  1761--1788.
\newblock \href {https://doi.org/10.1137/080737046}
  {\path{doi:10.1137/080737046}}.

\bibitem{Bentley1975}
J.~L. Bentley, Multidimensional binary search trees used for associative
  searching, Commun. ACM 18~(9) (1975) 509--517.
\newblock \href {https://doi.org/10.1145/361002.361007}
  {\path{doi:10.1145/361002.361007}}.

\bibitem{Omohundro1989}
S.~M. Omohundro, Five balltree construction algorithms, Tech. Rep. TR-89-063,
  International Computer Science Institute, Berkeley, CA (1989).

\bibitem{SaadSchultz1986}
Y.~Saad, M.~H. Schultz, {GMRES}: A generalized minimal residual algorithm for
  solving nonsymmetric linear systems, SIAM J. Sci. Stat. Comput. 7~(3) (1986)
  856--869.
\newblock \href {https://doi.org/10.1137/0907058} {\path{doi:10.1137/0907058}}.

\bibitem{Bremer2012}
J.~Bremer, On the {Nystr\"om} discretization of integral equations on planar
  curves with corners, Appl. Comput. Harmon. Anal. 32~(1) (2012) 45--64.
\newblock \href {https://doi.org/10.1016/j.acha.2011.03.002}
  {\path{doi:10.1016/j.acha.2011.03.002}}.

\bibitem{biejl}
X.~Gao, J.~Kaye, A.~H. Barnett,
  \href{https://github.com/xuanzhaogao/DielectricBIE.jl}{{DielectricBIE.jl}: A
  {J}ulia package for boundary integral equation solvers in dielectric
  electrostatics} (2026).
\newline\urlprefix\url{https://github.com/xuanzhaogao/DielectricBIE.jl}

\bibitem{BezansonEtAl2017}
J.~Bezanson, A.~Edelman, S.~Karpinski, V.~B. Shah, {Julia}: A fresh approach to
  numerical computing, SIAM Rev. 59~(1) (2017) 65--98.
\newblock \href {https://doi.org/10.1137/141000671}
  {\path{doi:10.1137/141000671}}.

\bibitem{MalhotraSCTL}
D.~Malhotra, \href{https://github.com/dmalhotra/SCTL}{{SCTL}: Scientific
  computing template library}, software library; accessed November 12, 2026
  (2026).
\newline\urlprefix\url{https://github.com/dmalhotra/SCTL}

\bibitem{DanischKrumbiegel2021}
S.~Danisch, J.~Krumbiegel, {Makie.jl}: Flexible high-performance data
  visualization for {Julia}, J. Open Source Softw. 6~(65) (2021) 3349.
\newblock \href {https://doi.org/10.21105/joss.03349}
  {\path{doi:10.21105/joss.03349}}.

\bibitem{RachhGreengard2016}
M.~Rachh, L.~Greengard, Integral equation methods for elastance and mobility
  problems in two dimensions, SIAM J. Numer. Anal. 54~(5) (2016) 2889--2909.
\newblock \href {https://doi.org/10.1137/15M103251X}
  {\path{doi:10.1137/15M103251X}}.

\bibitem{MUKHOPADHYAY2006}
S.~Mukhopadhyay, N.~Majumdar, On the influence of uniform singularity
  distributions (2006).
\newblock \href {http://arxiv.org/abs/math-ph/0603051}
  {\path{arXiv:math-ph/0603051}}.

\bibitem{cramer2013essentials}
C.~J. Cramer, Essentials of Computational Chemistry: Theories and Models, 2nd
  Edition, Wiley, Chichester, 2004.

\bibitem{PhysRevLett.106.236805}
T.~O. Wehling, E.~{\c{S}}a{\c{s}}{\i}o{\u{g}}lu, C.~Friedrich, A.~I.
  Lichtenstein, M.~I. Katsnelson, et~al., Strength of effective {C}oulomb
  interactions in graphene and graphite, Phys. Rev. Lett. 106~(23) (2011)
  236805.
\newblock \href {https://doi.org/10.1103/PhysRevLett.106.236805}
  {\path{doi:10.1103/PhysRevLett.106.236805}}.

\bibitem{Duffy1982}
M.~G. Duffy, Quadrature over a pyramid or cube of integrands with a singularity
  at a vertex, SIAM J. Numer. Anal. 19~(6) (1982) 1260--1262.
\newblock \href {https://doi.org/10.1137/0719090} {\path{doi:10.1137/0719090}}.

\bibitem{JohnstonElliott2005}
P.~R. Johnston, D.~Elliott, A sinh transformation for evaluating nearly
  singular boundary element integrals, Int. J. Numer. Methods Eng. 62~(4)
  (2005) 564--578.
\newblock \href {https://doi.org/10.1002/nme.1208}
  {\path{doi:10.1002/nme.1208}}.

\bibitem{Dekker1971}
T.~J. Dekker, A floating-point technique for extending the available precision,
  Numer. Math. 18~(3) (1971) 224--242.
\newblock \href {https://doi.org/10.1007/BF01397083}
  {\path{doi:10.1007/BF01397083}}.

\bibitem{DoubleFloats}
J.~Sarnoff, {JuliaMath},
  \href{https://github.com/JuliaMath/DoubleFloats.jl}{{DoubleFloats.jl}:
  Extended precision float and complex types}, software library; accessed
  December 8, 2026 (2026).
\newline\urlprefix\url{https://github.com/JuliaMath/DoubleFloats.jl}

\end{thebibliography}
\end{document}